\documentclass[a4paper,fleqn]{cas-sc}

\usepackage[authoryear,longnamesfirst]{natbib}
\usepackage{amsmath,amssymb,amsthm,mathtools,bm,booktabs}

\ExplSyntaxOn
\keys_define:nn { cas / fig } { unknown .code:n = \tl_set:Nx \l_fig_pos_tl { \l_keys_key_str } }
\cs_set:Npn \__first_footerline: { \group_begin: \small \sffamily \__short_authors: \group_end: }
\ExplSyntaxOff
\usepackage{enumitem}

\newtheorem{theorem}{Theorem}
\newtheorem{proposition}[theorem]{Proposition}
\newtheorem{lemma}[theorem]{Lemma}
\newtheorem{corollary}[theorem]{Corollary}
\newdefinition{definition}[theorem]{Definition}
\newdefinition{remark}[theorem]{Remark}
\newproof{pf}{Proof}

\newcommand{\R}{\mathbb{R}}
\newcommand{\N}{\mathcal{N}}
\newcommand{\Mb}{\bar{\bm{\mathcal{M}}}}
\newcommand{\norm}[1]{\left\lVert #1 \right\rVert}
\DeclareMathOperator{\range}{range}
\DeclareMathOperator{\diag}{diag}

\begin{document}
\let\WriteBookmarks\relax
\renewcommand{\topfraction}{.9}
\renewcommand{\bottomfraction}{.7}
\renewcommand{\textfraction}{.1}
\renewcommand{\floatpagefraction}{.8}
\setcounter{topnumber}{3}\setcounter{totalnumber}{5}

\shorttitle{Train the trunk, solve for the branch}
\shortauthors{J. W. van Beek et al.}

\title[mode=title]{Train the trunk, solve for the branch: a two-grid theory of
deep-learning hybrid solvers for diffusion and wave problems}

\author[1]{Jan Willem van Beek}

\author[1]{Victorita Dolean}[orcid=0000-0002-5885-1903]
\ead{v.dolean.maini@tue.nl}
\cortext[1]{Corresponding author}
\cormark[1]

\author[2]{Florian Richard}

\address[1]{Department of Mathematics and Computer Science, Eindhoven University
of Technology, Eindhoven, The Netherlands}
\address[2]{Institut Polytechnique de Paris, Palaiseau, France}

\begin{abstract}
Deep-learning hybrid iterative methods solve discretised physical problems by
alternating a classical smoother with a correction computed by a neural operator.
They can stagnate on error components too oscillatory for the network and too
smooth for the smoother, a \emph{spectral gap}. Existing theory either bounds
norms or assumes which components each part removes. We analyse the cycle mode by
mode, without such assumptions. When the corrector is linear in the residual, the
cycle is a classical two-grid cycle, with the trunk as prolongation and the branch
as restriction and coarse solve. Expanding the \emph{input} of the corrector in
the eigenvectors of the smoother gives an exact identity and shows what training
cannot repair. A trunk with $p$ basis functions removes at best the $p$ slowest
modes; the next one is reduced by the smoother alone, which limits the contraction
of one cycle for any branch and any training. For indefinite problems one cycle
can contract in norm only if $p$ reaches the number of negative eigenvalues.
DeepONets trained end to end stay above this bound and, for Helmholtz problems,
diverge at high wavenumbers. We instead train the trunk alone, without solution
data, to capture the modes that the smoother leaves, and obtain the branch from a
Galerkin solve. This reaches the bound for Helmholtz problems with Dirichlet conditions in one and
two dimensions, and comes close to it with absorbing boundaries.
\end{abstract}

\begin{keywords}
physics-informed learning \sep hybrid iterative methods \sep neural operators \sep two-grid methods \sep
spectral gap \sep spectral bias \sep DeepONet \sep Helmholtz equation
\MSC{65F10, 65N55, 65F08, 68T07}
\end{keywords}

\maketitle

\section{Introduction}\label{sec:intro}

\begin{figure}[!ht]
\centering
\includegraphics[width=\textwidth]{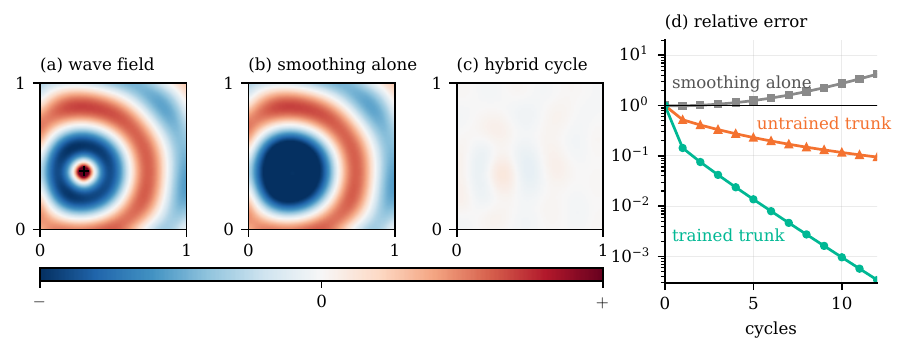}
\caption{Wave from a point source (cross) in a square with absorbing sides,
$\kappa=12$: (a) solution; (b), (c) error after three cycles, real parts on one
colour scale; (d) error norm. The trunk has $p=32$ functions, a Galerkin branch,
and is trained on the trunk objective or left at initialisation.}
\label{fig:waves}
\end{figure}

Many physical phenomena are described by linear partial differential equations
(PDEs): the steady diffusion of heat or charge by the Poisson equation,
time-harmonic acoustic waves by the Helmholtz equation. Discretisation leads to
large linear systems $\mathbf{A}\mathbf{u}=\mathbf{f}$. Classical stationary iterations such as Jacobi,
Gauss--Seidel and weighted relaxation damp the oscillatory components of the
error quickly and the smooth ones slowly or not at all; for waves they even
amplify the smoothest ones, and diverge (Figure~\ref{fig:waves}). Neural networks
trained by gradient descent have the opposite property, a \emph{spectral bias}:
they capture the low-frequency content of a target early in training and the
high-frequency content only much later
\citep{rahaman2019,xu2020frequency,basri2020}. In supervised learning this is a
limitation, to be mitigated by Fourier features \citep{tancik2020} or periodic
activations \citep{sitzmann2020}. Here it suggests combining the two: a learned
correction removes the smooth error that a smoother leaves behind.

Hybrid iterative methods of HINTS type \citep{zhang2024hints} are based on
this idea. A classical smoother step is interleaved with a correction
produced by a trained neural operator acting on the current residual, and
convergence close to uniform across the eigenmodes is reported in regimes where
the smoother alone stagnates. We refer to the resulting fixed-point
iteration as a deep-learning hybrid iterative method (DL-HIM). Among the
variants, the method of \citet{hu2025mionet} replaces the DeepONet by a
multiple-input operator network (MIONet
of \citet{jin2022mionet}), and the trunk-basis approach of
\citet{kopanicakova2025deeponet} solves exactly on the trunk space rather
than learning the coefficients; \citet{sun2025green} use a learned
Green's function as the neural component, and
\citet{meng2026overview} survey the field.

Despite these promising results, the robustness of such methods is not well
understood. The same construction has been observed to stagnate at
\emph{false fixed points}, where the learned update vanishes while the
residual remains large, with an outcome that is sensitive to the training
paradigm and to the update strategy \citep{wu2026reliable}. The available
convergence theory does not distinguish between these situations.
\citet{hu2025mionet} prove that the method converges if the smoother does and if the
number of smoothing steps is large enough, for any linear corrector, trained or not. For
the Poisson equation they also bound the convergence rate from above, under a
generalisation assumption on the network, by the errors that the network makes on the
eigenvectors, which are assumed small at low frequencies. These
results give sufficient conditions. They do not tell what limits a given network or what
no training can achieve, and they do not cover wave problems, for which the smoother
diverges. This paper aims to characterise when the complementarity between smoother and
network leads to convergence, and when it does not.

\begin{figure}[!ht]
\centering
\includegraphics[width=\textwidth]{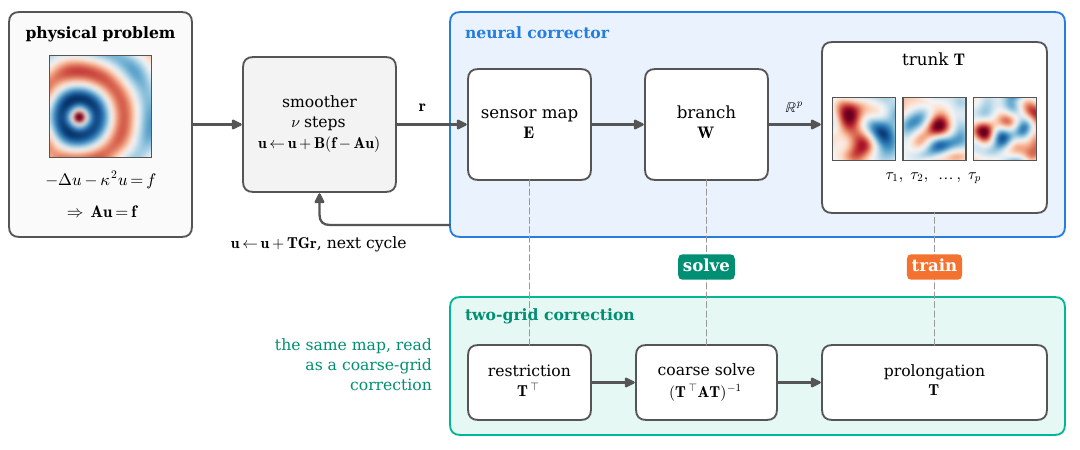}
\caption{One cycle of a hybrid method (top) and its two-grid reading (bottom). We
train the trunk, on an objective that contains only $\mathbf{A}$ and the smoother, and
obtain the branch by a coarse solve.}
\label{fig:cycle}
\end{figure}

The training considered here is physics-informed in the following sense: the discretised PDE enters the
loss through its matrix $\mathbf{A}$. The objective that we derive for the trunk contains
only $\mathbf{A}$ and the smoother, and needs no solution data (Figure~\ref{fig:cycle}).

\paragraph{Contributions.} The failure reported in practice concerns
\emph{which} error components survive after one cycle, and a norm bound, being a supremum
over all of them, cannot characterise this precisely. We therefore analyse the hybrid cycle mode
by mode. The contributions of the paper are as follows.
\begin{enumerate}[leftmargin=1.6em,itemsep=1pt,topsep=3pt]
  \item \emph{General two-grid structure.} \citet{kopanicakova2025deeponet} interpret a
  DeepONet as a coarse-level correction, with the trunk as prolongation. We
  make this reading exact for every corrector that is linear in the residual
  (Proposition~\ref{prop:structure}): e.g. a DeepONet with a linear branch, the
  MIONet at fixed coefficient and the Fourier neural solver of
  \citet{cui2025fns} are all of the form $\Mb=\mathbf{T}\mathbf{G}$, the trunk-basis method is
  the Galerkin choice of $\mathbf{G}$, and for HINTS the range of the correction is
  still that of $\mathbf{T}$.
  \item \emph{Modal identity and gap profile.} Expanding the \emph{input} of
  the corrector in the exact eigenvectors of the smoother gives an identity
  without assumptions, see \eqref{eq:modal}: the cycle maps mode $j$
  to its smoothing factor to the power $\nu$ times the error that the
  corrector leaves on that mode. The product, one number per mode, is the gap
  profile (Definition~\ref{def:gap}). For the one-dimensional Poisson equation and
  Richardson smoothing, \citet{hu2025mionet} use this expansion inside a proof, to bound the
  convergence rate from above. We state it for any matrix, smoother and linear corrector, and
  use it to measure a given network. It replaces the two assumptions of the local Fourier analysis of
  \citet{cui2025fns} by measured quantities, and it is computed by one
  application of the corrector per mode.
  \item \emph{Lower bounds.} The corrector can only remove error in the span of
  the $p$ trunk functions. For any branch, linear or not, the profile is therefore
  at least the smoothing factor to the power $\nu$ times the sine of the angle
  between the mode and this span (Proposition~\ref{prop:split}). At best, a trunk
  removes the $p$ modes that the smoother damps most slowly; the next one is
  reduced by the smoother alone. Whatever the network and its training, the
  contraction factor of one cycle in norm is thus at least the $(p+1)$-th largest
  smoothing factor, in modulus, to the power $\nu$ (Theorem~\ref{thm:floor}). At
  fixed $p$ this bound increases under mesh refinement. For indefinite problems the
  smoother amplifies one mode for each negative eigenvalue, so that one cycle
  contracts only if $p$ is at least their number (Corollary~\ref{cor:pminus}). The
  profile also splits exactly into a trunk part and a branch part, which tells
  which of the two limits a given network.
  \item \emph{Training objectives.} Up to a common factor, the squared
  Frobenius norm of the cycle is the sum of an objective for the trunk and a
  convex objective for the branch, and minimising them one after the other
  gives a global minimiser (Section~\ref{sec:objectives},
  Corollary~\ref{cor:separate}). The trunk
  objective needs products with $\mathbf{A}$ and the smoother only, no solution data
  and no branch; for symmetric positive definite problems its branch is the
  Galerkin solve of \citet{kopanicakova2025deeponet}.
\end{enumerate}

\paragraph{Numerical experiments.} Section~\ref{sec:exp} tests the theory on
Poisson and Helmholtz problems in one and two dimensions. The main findings are:
\begin{itemize}[leftmargin=1.6em,itemsep=1pt,topsep=3pt]
  \item DeepONets trained end to end learn the smooth modes, and the gap profile
  shows whether the trunk or the branch limits them. For Helmholtz problems they
  diverge at high wavenumbers.
  \item A trunk trained alone, on the trunk objective, with a Galerkin solve as
  branch, reaches the lower bound for Helmholtz problems with Dirichlet conditions
  and comes close to it with absorbing boundaries.
  \item One trunk can serve a whole range of wavenumbers; only the Galerkin solve is
  repeated for each of them.
  \item As a preconditioner for GMRES the cycle needs at most ten iterations, also
  near a resonance, where iterating the cycle alone can fail.
\end{itemize}
Figure~\ref{fig:waves} shows the outcome for a wave in two dimensions: after three cycles
the error is $4\%$ of the initial one with the trained trunk and $33\%$ with an untrained one,
and it grows with the smoother alone.

\paragraph{Scope.} The lower bounds concern one cycle and are measured in norm: they
limit the error reduction that a single cycle can guarantee. Over many cycles the
convergence factor can be smaller (Remark~\ref{rem:pole}). The experiments are model
problems: the trunks are trained on meshes with at most $1024$ unknowns, and some are
then used, without retraining, on meshes with up to $3969$.

\paragraph{Outline.} After the related work (Section~\ref{sec:related}), we write
the hybrid iteration as a two-grid method (Section~\ref{sec:structure}), derive the
gap profile, the lower bounds and the training objectives (Section~\ref{sec:modal}),
and test them numerically (Section~\ref{sec:exp}). Section~\ref{sec:concl} discusses
limitations and future work. The appendices contain the extension to complex
problems with the proofs for the objectives (\ref{sec:appcomplex}), further neural
correctors (\ref{sec:appinstances}) and further experiments (\ref{sec:app}).

\section{Related work}\label{sec:related}

\paragraph{Hybrid and learned iterative solvers.} HINTS \citep{zhang2024hints},
which can also be placed inside a multigrid hierarchy, belongs to a larger
family of learned components for linear solvers \citep{meng2026overview}: learned
updates that keep the fixed point of an iteration \citep{hsieh2019}, multigrid
prolongations trained on a measure of the two-grid convergence factor
\citep{katrutsa2020,greenfeld2019,luz2020}, Helmholtz preconditioners built on
multigrid components \citep{azulay2023}, and nodal neural solvers
\citep{liu2025nodal}. \citet{kopanicakova2025deeponet} place the DeepONet
correction in the subspace correction framework and note that HINTS mimics a
two-level method as long as the smoother and network complement each other
spectrally. In their trunk-basis method, the trunk supplies the coarse space and
the coarse problem is solved exactly. \citet{oh2026trunk} question whether such a
trunk has to be trained at all: for constant coefficients an untrained one is as
good as piecewise polynomials, and training pays off for high contrast with a
loss in the energy norm. Our trunk objective goes further in this direction,
since it contains the smoother itself. The convergence result of
\citet{hu2025mionet} and the reliability study of \citet{wu2026reliable} were
discussed above. For the Fourier neural solver, \citet{cui2025fns} give a
mode-resolved analysis in local Fourier form, under assumptions on which
frequencies the smoother and corrector handle, and observe that correctors of
DeepONet type struggle with intermediate frequencies. We make such an analysis
exact and assumption-free, and Theorem~\ref{thm:floor} is consistent with that
observation.

\paragraph{Learning the coarse solve.} \citet{melchers2026coarse} study the
complementary problem, a fixed coarse basis and a learned map from the residual
to the coarse coefficients. They find that the branch should be linear in the
residual and see it through its inner products with the basis, that sampling the
residual at sensors mostly fails, and that no architecture repairs a basis that
is too small. The last finding is exactly the representation gap identified in 
Section~\ref{sec:profile}. For Helmholtz problems, their
learned solves fall behind the exact one as the wavenumber grows, which is the
sensitivity expressed by \eqref{eq:accuracy}. They name a loss aimed at the
preconditioner as an open direction; the branch objective from
Section~\ref{sec:objectives} is one. Where they fix the
basis and learn the coarse solve, we learn the basis and keep the solve exact.

\paragraph{Two-grid convergence theory.} The classical theory bounds the norm of
the two-grid error propagator: through smoothing and approximation properties
\citep[\S6.1--6.2]{hackbusch1985}, through the exact identity of \citet{fvz2005},
a special case of the subspace correction framework \citep{xuzikatanov2002}, and
for inexact coarse solves through perturbation analyses
\citep{notay2007,xuzhang2022,xuzhang2024}; \citet{notay2010nonsym} treats the
nonsymmetric case. For symmetric positive definite problems, the optimal coarse
space of a given dimension is spanned by eigenvectors of the symmetrised smoothed
operator \citep{xuzikatanov2017,brannick2018}. Theorems~\ref{thm:floor}
and~\ref{thm:floorsv} are the counterparts for $\nu$ smoothing steps, a general
inner product, non-normal smoothers and nonlinear correctors. Mode-resolved
statements are the domain of local Fourier analysis
\citep{brandt1977,trottenberg2001}, which requires structured grids and
translation-invariant transfer operators. Our analysis is mode-resolved but
makes no structural assumption on the coarse space, here the span of a trained
trunk. Where two-grid theory has served as a training loss for prolongations
\citep{katrutsa2020,greenfeld2019,luz2020}, we use it to analyse a neural
corrector of fixed dimension inside a hybrid iteration.

\paragraph{Neural operators and spectral bias.} The corrections in DL-HIM are
neural operators, principally DeepONet \citep{lu2021} and the Fourier neural
operator \citep{li2021fno}. Their theory has concentrated on approximation and
generalisation \citep{nguyen2024}; instead, we analyse how the induced error
propagator composes with a smoother. Spectral bias, or the frequency principle
\citep{rahaman2019,xu2020frequency}, has been quantified per frequency
\citep{basri2020}, explained through the neural tangent kernel
\citep{jacot2018}, mitigated by input encodings \citep{tancik2020,sitzmann2020}
or by local, domain-decomposed architectures
\citep{dolean2024multilevel,dolean2026gated}, and studied for physics-informed
and operator learning by \citet{khodakarami2026}. In a hybrid method, it is not entirely
removed but exploited, and the gap profile measures whether the network and smoother
together cover the entire spectrum.

\paragraph{Classical iterative methods for Helmholtz.} For the indefinite
Helmholtz equation, Krylov, multigrid and domain decomposition methods all
degrade as the wavenumber grows \citep{ernst2012,gander2019class}. The standard
remedies are the shifted Laplacian preconditioner \citep{erlangga2006} and
coarse spaces that capture the troublesome part of the spectrum, such as those
of GenEO type \citep{spillane2014,dolean2015introduction}, extended to
indefinite and non-self-adjoint problems by \citet{bootland2023geneo} and built
from indefinite local operators by \citet{chaumontfrelet2026hkgeneo}.
Corollary~\ref{cor:pminus} is the analogous requirement for the trunk of a
hybrid method: the smoother amplifies some modes, and only the corrector can
remove them.

\section{The hybrid iteration and its two-grid structure}\label{sec:structure}

This section defines the iteration, recalls what a coarse-grid correction is, and
shows that the neural correctors of the literature are of this form. Matrices and
vectors are in bold; scalars, functions and matrix entries are not.

\paragraph{The hybrid cycle.} We solve $\mathbf{A}\mathbf{u}=\mathbf{f}$ with $\mathbf{A}\in\R^{n\times n}$ invertible, and write $\mathbf{r}=\mathbf{f}-\mathbf{A}\mathbf{u}$ for the
residual and $\mathbf{e}=\mathbf{u}^\ast-\mathbf{u}$ for the error. A classical stationary smoother is
$\mathbf{u}\leftarrow \mathbf{u}+\mathbf{B}(\mathbf{f}-\mathbf{A}\mathbf{u})$ with error propagator $\mathbf{S}=\mathbf{I}-\mathbf{B}\mathbf{A}$ and residual propagator
$\mathbf{S}_r=\mathbf{I}-\mathbf{A}\mathbf{B}=\mathbf{A}\mathbf{S}\mathbf{A}^{-1}$; damped Jacobi is $\mathbf{B}=\omega \mathbf{D}^{-1}$ and Richardson is
$\mathbf{B}=\omega \mathbf{I}$. A smoother is $\mathbf{A}$-convergent if $\norm{\mathbf{S}}_{\mathbf{A}}<1$, which holds for
Richardson with $0<\omega<2/\norm{\mathbf{A}}_2$ and for damped Jacobi with
$0<\omega<2/\rho(\mathbf{D}^{-1}\mathbf{A})$; for symmetric $\mathbf{B}$ one has $\norm{\mathbf{S}}_{\mathbf{A}}=\rho(\mathbf{S})$.

\begin{definition}[DL-HIM cycle]\label{def:cycle}
Let $\N_\theta:\R^n\to\R^n$ be a trained correction acting on the residual. One
\emph{cycle} of the deep-learning hybrid iterative method consists of $\nu$
smoothing steps followed by one neural step,
\begin{equation}\label{eq:cycle}
  \mathbf{u}\leftarrow \mathbf{u}+\mathbf{B}(\mathbf{f}-\mathbf{A}\mathbf{u})\quad(\nu\ \text{times}),
  \qquad
  \mathbf{u}\leftarrow \mathbf{u}+\N_\theta(\mathbf{f}-\mathbf{A}\mathbf{u}).
\end{equation}
\end{definition}

\begin{remark}[The boundary residual]\label{rem:boundary}
The residual fed to the corrector must contain the boundary residual. If the
boundary data $g_j$ of $\mathcal B_ju=g_j$ are a fixed input, as in the original
HINTS formulation, instead of $g_j-\mathcal B_ju^{\ell-1}$, their contributions
add up over $\ell$ steps to $\mathcal B_ju^{\ell}\approx\ell g_j$, and the
boundary residual grows without bound. We therefore treat the boundary rows as
part of $\mathbf{r}=\mathbf{f}-\mathbf{A}\mathbf{u}$. This mechanism for a false fixed point is unrelated to the
spectral gap studied here.
\end{remark}

When the correction is linear in $\mathbf{r}$ we denote the corresponding matrix by
$\Mb$, so that the error after one cycle is $\mathbf{e}\leftarrow \mathbf{U}\mathbf{e}$ with
\begin{equation}\label{eq:U}
  \mathbf{U}=(\mathbf{I}-\Mb \mathbf{A})\,\mathbf{S}^{\nu},
\end{equation}
and the method converges for every initial guess if and only if $\rho(\mathbf{U})<1$. The
ordering $\mathbf{S}^{\nu}(\mathbf{I}-\Mb \mathbf{A})$ has the same spectrum, so nothing below depends on
whether the smoothing is applied before or after the correction. Throughout, $\mathbf{A}$ is symmetric positive definite unless stated otherwise; the indefinite case is taken up in Section~\ref{sec:indef}. For a nonlinear $\N_\theta$ there is no
cycle matrix, and the one statement we make, Theorem~\ref{thm:floor}, is phrased for the error after one cycle.

\paragraph{Coarse-grid corrections.} In a classical two-grid method the residual is restricted to $p\ll n$ coarse
unknowns, a coarse problem is solved, and the result is prolongated back.

\begin{definition}[Two-grid form]\label{def:twogrid}
A linear corrector $\Mb\in\R^{n\times n}$ has \emph{two-grid form} if
\begin{equation}\label{eq:TG}
  \Mb=\mathbf{T}\mathbf{G},\qquad \mathbf{T}\in\R^{n\times p}\ \text{of full rank},\quad \mathbf{G}\in\R^{p\times n},
\end{equation}
with $p<n$. Then $\mathbf{I}-\Mb \mathbf{A}$ is a coarse-grid correction with
\emph{prolongation} $\mathbf{T}$, and with $\mathbf{G}$ in the role of restriction and coarse
solve together. The \emph{Galerkin} choice is
$\mathbf{G}=\mathbf{A}_c^{-1}\mathbf{T}^{\top}$ with $\mathbf{A}_c=\mathbf{T}^{\top}\mathbf{A}\mathbf{T}$, assumed nonsingular. Then $\mathbf{I}-\Mb \mathbf{A}$ is
a projector onto a complement of $\range \mathbf{T}$, and it is $\mathbf{A}$-orthogonal when $\mathbf{A}$
is symmetric positive definite.
\end{definition}

In classical methods $\mathbf{T}$ and $\mathbf{G}$ are constructed, and the Galerkin choice is
optimal in the energy norm. In a neural operator both are obtained by training,
and Section~\ref{sec:modal} quantifies, mode by mode, the deviation of the trained
branch from the Galerkin choice. Since $\range\Mb\subseteq\range \mathbf{T}$, the
correction only removes error in $\range \mathbf{T}$: for any $\mathbf{G}$ and any orthogonal
projector $\bm{\Pi}_{\mathbf{T}}$ onto $\range \mathbf{T}$, $(\mathbf{I}-\bm{\Pi}_{\mathbf{T}})(\mathbf{I}-\Mb \mathbf{A})\mathbf{e}=(\mathbf{I}-\bm{\Pi}_{\mathbf{T}})\mathbf{e}$. The rest is
left to the smoother, which is why the angle between a mode and $\range \mathbf{T}$ is the
quantity in Proposition~\ref{prop:split}.

\paragraph{DeepONet.} Let $\mathbf{x}_1,\dots,\mathbf{x}_n$ be the nodes of the solver mesh,
$\tau=(\tau_1,\dots,\tau_p)$ the trunk functions and $\beta$ the branch.
Inside the iteration the residual $\mathbf{r}\in\R^{n}$ is first mapped to its values
at the $q$ branch sensors, which is a linear map $\mathbf{E}\in\R^{q\times n}$, the
\emph{sensor map}. In HINTS it is a scaling, with interpolation when sensors and
mesh differ; in \citet{hu2025mionet} it evaluates at the sensors the finite element
function whose load vector is $\mathbf{r}$. The branch then produces coefficients
$\beta(\mathbf{E}\mathbf{r})\in\R^{p}$, and the correction at node $\mathbf{x}_i$ is
$\sum_{j}\beta_j(\mathbf{E}\mathbf{r})\tau_j(\mathbf{x}_i)+b_0$. With the trunk matrix
\begin{equation}\label{eq:T}
  \mathbf{T}\in\R^{n\times p},\qquad T_{ij}=b(\mathbf{x}_i)\,\tau_j(\mathbf{x}_i),
\end{equation}
where $b$ is the boundary factor if one is applied, an $x(x-1)$-type factor
in HINTS, and $b\equiv1$ otherwise, every DeepONet correction is
$\N(\mathbf{r})=\mathbf{T}\beta(\mathbf{E}\mathbf{r})+b_0\mathbf 1$: the trunk provides a fixed $p$-dimensional space, and the branch determines the coefficients in it.

\begin{proposition}[Two-grid structure of a DeepONet]\label{prop:structure}
If the branch acting on $\mathbf{r}$ has no activation and no bias, so that
$\beta(\mathbf{z})=\mathbf{W}\mathbf{z}$ with $\mathbf{W}\in\R^{p\times q}$, and $b_0=0$, then the correction is
linear and has the two-grid form \eqref{eq:TG} with the trunk matrix
\eqref{eq:T} as prolongation and
\begin{equation}\label{eq:G}
  \mathbf{G}=\mathbf{W}\mathbf{E}\in\R^{p\times n}.
\end{equation}
\end{proposition}

A deep linear branch $\mathbf{W}=\mathbf{W}_L\cdots \mathbf{W}_1$ gives the same form. This is the
dictionary of Figure~\ref{fig:cycle}: the trunk is the prolongation, the sensor
map the restriction, and the branch a coarse solve, exact or not. Since $\mathbf{E}$ is
fixed, only $\mathbf{W}$ is trained, and we also call the product $\mathbf{G}=\mathbf{W}\mathbf{E}$ the branch; when the
sensors are the mesh nodes, $\mathbf{E}=\mathbf{I}$ and the two coincide. Since $\mathbf{T}$
depends only on the solver mesh and $\mathbf{E}$ only on the sensor grid, one trained
network yields a pair $(\mathbf{T},\mathbf{G})$ for each mesh, which is how HINTS reuses a DeepONet
across discretisations.

\paragraph{Trunk-basis DeepONet.} \citet[\S4.2]{kopanicakova2025deeponet} train a
DeepONet, discard its branch, orthogonalise the trunk outputs on the solver mesh
by a QR factorisation that drops columns with a small diagonal entry, and use
\begin{equation}\label{eq:tb}
  \mathbf{G}=(\mathbf{T}^{\top}\mathbf{A}\mathbf{T})^{-1}\mathbf{T}^{\top},
\end{equation}
the Galerkin choice of Definition~\ref{def:twogrid}. The orthogonalisation does
not change $\range \mathbf{T}$, on which alone the correction depends. Since the
correction is linear and symmetric it can precondition a Krylov method, and the
authors use it in two-level, multilevel and additive Schwarz preconditioners. They
already read the DeepONet as a coarse-level correction, with the branch in the
role of $\mathbf{A}_c^{-1}$ \citep[\S4.1]{kopanicakova2025deeponet};
Proposition~\ref{prop:structure} makes this exact for a linear branch.

\paragraph{Other architectures.} Table~\ref{tab:instances} lists the
correctors of the literature in the vocabulary of Figure~\ref{fig:cycle}. The
MIONet of \citet{hu2025mionet} and the Fourier neural solver of
\citet{cui2025fns} also have the two-grid form \eqref{eq:TG}. The DeepONet of HINTS
\citep{zhang2024hints} has a nonlinear branch and does not, but its corrections
still lie in $\range \mathbf{T}$, which is all that Theorem~\ref{thm:floor} uses. These three
are described in detail in Appendix~\ref{sec:appinstances}.

\begin{table}[!htbp]
\centering\small
\caption{Neural correctors in two-grid terms, with the columns of
Figure~\ref{fig:cycle}. In \eqref{eq:TG}, $\mathbf{G}$ is the product of the coarse solve and
the restriction. Here $k$ is a coefficient, $\mu$ the parameters of the PDE, and
$\mathbf{F}$, $\mathbf{C}$, $\widetilde{\bm{\Lambda}}$, $J$ are defined in Appendix~\ref{sec:appinstances}.}
\label{tab:instances}
\setlength{\tabcolsep}{5pt}
\begin{tabular}{lllll}
\toprule
 & sensor map & branch & trunk & linear\\
 & = restriction & = coarse solve & = prolongation $\mathbf{T}$ & in $\mathbf{r}$\\
\midrule
Two-grid method, Galerkin & $\mathbf{T}^{\top}$ & $(\mathbf{T}^{\top}\mathbf{A}\mathbf{T})^{-1}$ & interpolation & yes\\
\midrule
DeepONet, linear branch & $\mathbf{E}$ & $\mathbf{W}$ & trunk functions & yes\\
Trunk-basis \citep{kopanicakova2025deeponet} & $\mathbf{T}^{\top}$ & $(\mathbf{T}^{\top}\mathbf{A}\mathbf{T})^{-1}$ & trunk functions & yes\\
MIONet \citep{hu2025mionet} & $\mathbf{E}$ & $\diag(\mathbf{c}(k))\,\mathbf{W}$ & trunk functions & for fixed $k$\\
HINTS \citep{zhang2024hints} & $\mathbf{E}$ & nonlinear $\beta$ & trunk functions & no\\
Fourier neural solver \citep{cui2025fns} & $\mathbf{T}^{*}$ & $\widetilde{\bm{\Lambda}}_J$ & $(\mathbf{F}\mathbf{C})_J$ & for fixed $\mu$\\
\bottomrule
\end{tabular}
\end{table}

\section{Modal analysis of the hybrid cycle}\label{sec:modal}

The usual norm bounds show the fact that some components of the error are slowly reduced, but they are often illustrative of the worst-case scenario. In what follows, we will refine this information by answering a sequence of questions, thus deconstructing the combined effect of the smoother and the operator.
\begin{center}\small
\begin{tabular}{lll}
\toprule
Question & Answer & \\
\midrule
Which modes survive one cycle? & $\mathbf{U}\bm{\varphi}_j=s_j^{\nu}\mathbf{e}_j$, the gap profile
  $\gamma_j=\norm{\mathbf{U}\bm{\varphi}_j}_{\mathbf{A}}$ & Section~\ref{sec:profile}\\
Is the trunk or the branch responsible? &
  $\gamma_j^{2}=s_j^{2\nu}(\sin^{2}\theta_j+\delta_j^{2})$: trunk part and branch part
  & Section~\ref{sec:profile}\\
What can no network improve? & $\norm{\mathbf{U}}_{\mathbf{A}}\ge|s|_{(p+1)}^{\nu}$ for every trunk of
  dimension $p$ & Section~\ref{sec:floor}\\
What changes for waves? & contraction in norm needs $p\ge n_-$ &
  Section~\ref{sec:indef}\\
How is the bound reached? & minimise $L(\mathbf{T})$, then solve for the branch &
  Section~\ref{sec:objectives}\\
\bottomrule
\end{tabular}
\end{center}
The first two subsections assume that $\mathbf{A}$ is symmetric positive definite, as in
diffusion problems. Complex problems are treated in Appendix~\ref{sec:complex}.

\subsection{The gap profile and its two parts}\label{sec:profile}

\paragraph{Smoother modes.} We work in the eigenvector basis of the smoother, and first state in which sense they are
orthonormal. The lemma below covers indefinite matrices as well, for later use.

\begin{lemma}[Smoother modes]\label{lem:modes}
Let $\mathbf{A}$ be symmetric and let the smoother matrix $\mathbf{B}$ be symmetric positive
definite. Then $\mathbf{S}=\mathbf{I}-\mathbf{B}\mathbf{A}$ is self-adjoint in the inner product
$\langle \mathbf{v},\mathbf{w}\rangle_{\mathbf{B}^{-1}}=\mathbf{v}^{\top}\mathbf{B}^{-1}\mathbf{w}$. Hence it has real eigenvalues
$s_1,\dots,s_n$ and a basis of eigenvectors $\bm{\psi}_1,\dots,\bm{\psi}_n$ with
\begin{equation}\label{eq:psimodes}
  \mathbf{S}\bm{\psi}_j=s_j\bm{\psi}_j,\qquad
  \bm{\psi}_i^{\top}\mathbf{B}^{-1}\bm{\psi}_j=\delta_{ij},\qquad
  \bm{\psi}_i^{\top}\mathbf{A}\,\bm{\psi}_j=(1-s_j)\,\delta_{ij}.
\end{equation}
If $\mathbf{A}$ is in addition positive definite, then $s_j<1$ for all $j$, and the
rescaled vectors $\bm{\varphi}_j=(1-s_j)^{-1/2}\bm{\psi}_j$ form a basis of eigenvectors
of $\mathbf{S}$ that is orthonormal in the energy inner product
$\langle \mathbf{v},\mathbf{w}\rangle_{\mathbf{A}}=\mathbf{v}^{\top}\mathbf{A}\mathbf{w}$,
\begin{equation}\label{eq:smodes}
  \mathbf{S}\bm{\varphi}_j=s_j\bm{\varphi}_j,\qquad \langle\bm{\varphi}_i,\bm{\varphi}_j\rangle_{\mathbf{A}}=\delta_{ij}.
\end{equation}
\end{lemma}

\begin{pf}
$\mathbf{B}^{-1}\mathbf{S}=\mathbf{B}^{-1}-\mathbf{A}$ is symmetric, so
$\langle \mathbf{S}\mathbf{v},\mathbf{w}\rangle_{\mathbf{B}^{-1}}=\langle \mathbf{v},\mathbf{S}\mathbf{w}\rangle_{\mathbf{B}^{-1}}$, and the spectral
theorem in the inner product $\langle\cdot,\cdot\rangle_{\mathbf{B}^{-1}}$ gives real
eigenvalues and a $\mathbf{B}^{-1}$-orthonormal basis of eigenvectors. From
$\mathbf{B}\mathbf{A}\bm{\psi}_j=(1-s_j)\bm{\psi}_j$ we get
$\bm{\psi}_i^{\top}\mathbf{A}\bm{\psi}_j=(1-s_j)\bm{\psi}_i^{\top}\mathbf{B}^{-1}\bm{\psi}_j$, which is the third
relation. If $\mathbf{A}$ is positive definite then $1-s_j=\bm{\psi}_j^{\top}\mathbf{A}\bm{\psi}_j>0$, and
dividing $\bm{\psi}_j$ by $(1-s_j)^{1/2}$ turns the third relation into
\eqref{eq:smodes}. \qed
\end{pf}

We call the $\bm{\varphi}_j$ (or the $\bm{\psi}_j$ when $\mathbf{A}$ is indefinite) the
\emph{smoother modes}. For Richardson, and for damped Jacobi when the diagonal of
$\mathbf{A}$ is constant, they are the eigenvectors of $\mathbf{A}$; in general they are those of
the pencil $(\mathbf{A},\mathbf{B}^{-1})$.

\paragraph{Which modes survive one cycle.} The next identity follows a single mode through the cycle.

\begin{proposition}[Modal identity]\label{prop:modal}
Let $\Mb\in\R^{n\times n}$ be any linear corrector, $\mathbf{U}=(\mathbf{I}-\Mb \mathbf{A})\mathbf{S}^{\nu}$, and let
$\bm{\varphi}_j$ be an eigenvector of $\mathbf{S}$ with eigenvalue $s_j$. Let
$\mathbf{e}_j:=(\mathbf{I}-\Mb \mathbf{A})\bm{\varphi}_j$ be the \emph{corrector error on mode $j$}, that is, what
remains of mode $j$ after the neural step. Then
\begin{equation}\label{eq:modal}
  \mathbf{U}\bm{\varphi}_j=s_j^{\nu}\,\mathbf{e}_j,\qquad j=1,\dots,n .
\end{equation}
\end{proposition}

\begin{pf}
$\mathbf{S}^{\nu}\bm{\varphi}_j=s_j^{\nu}\bm{\varphi}_j$. \qed
\end{pf}

Start from an error that consists of
mode $j$ only. The $\nu$ smoothing steps multiply it by $s_j^{\nu}$ and do not change its
shape. The neural step then replaces $\bm{\varphi}_j$ by $\mathbf{e}_j$: a perfect corrector gives
$\mathbf{e}_j=\mathbf{0}$, and a corrector that does nothing on this mode gives $\mathbf{e}_j=\bm{\varphi}_j$. In
general $\mathbf{e}_j$ is not a multiple of $\bm{\varphi}_j$, because the network can create error in
other modes. We now measure its size for each mode.

For the one-dimensional Poisson equation and Richardson smoothing, the expansion
\eqref{eq:modal} appears in the convergence proof of \citet{hu2025mionet}, who estimate the
norm of the cycle from above by the sum over the modes of $|s_j|^{\nu}\norm{\mathbf{e}_j}$. We
need no such estimate: the terms are computed one by one for a given network, and each of
them bounds the norm from below, as shown next.

\begin{definition}[Gap profile]\label{def:gap}
Let $\mathbf{A}$ be SPD and let the $\bm{\varphi}_j$ be the energy-orthonormal smoother
modes \eqref{eq:smodes}. The \emph{gap profile} of a hybrid cycle is the
sequence
$\gamma_j=|s_j|^{\nu}\norm{\mathbf{e}_j}_{\mathbf{A}}=\norm{\mathbf{U}\bm{\varphi}_j}_{\mathbf{A}}$, $j=1,\dots,n$. The
\emph{spectral gap} is the set of modes $j$ with
$\gamma_j\ge\tfrac12\max_i\gamma_i$.
\end{definition}

In other words, $\gamma_j$ is the size of the error that one cycle leaves when the
initial error is mode $j$ with unit energy. The norm $\norm{\mathbf{U}}_{\mathbf{A}}$ is the largest size
that can be left over all initial errors of unit energy, hence
\begin{equation}\label{eq:modalnorm}
  \max_j\gamma_j\le\norm{\mathbf{U}}_{\mathbf{A}} .
\end{equation}
One badly reduced mode is thus enough to make the cycle slow in norm.

\begin{figure}[!ht]
\centering
\includegraphics[width=\textwidth]{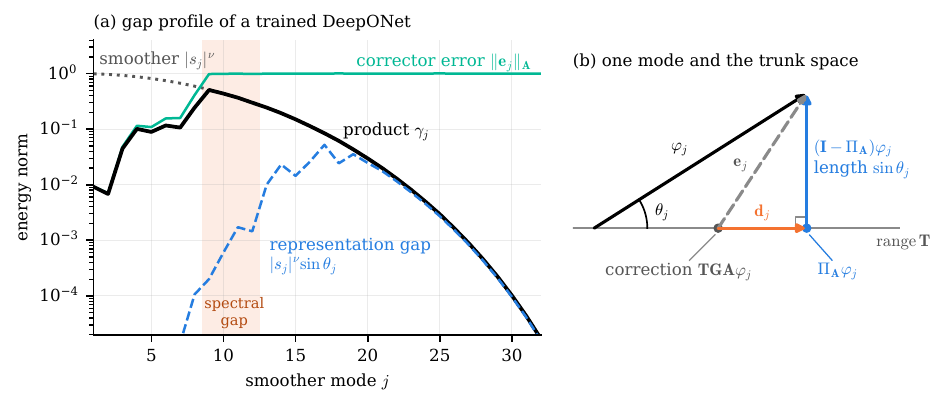}
\caption{(a) Gap profile of a DeepONet trained on the error loss (Poisson,
$N=63$, $p=32$, $\nu=10$). Shaded: the spectral gap of Definition~\ref{def:gap}.
(b) One mode $\bm{\varphi}_j$ of unit energy: no branch reaches the part outside
$\range \mathbf{T}$ (blue); the Galerkin branch removes $\mathbf{d}_j$ (orange).}
\label{fig:splitting}
\end{figure}

The profile also explains where this mode is found. It is the product of two factors
that are small at opposite ends of the spectrum. The factor of the smoother,
$|s_j|^{\nu}$, is small for oscillatory modes and close to one for smooth ones. The
factor of the network, $\norm{\mathbf{e}_j}_{\mathbf{A}}$, is small for the modes that it has learned,
usually the smooth ones, and close to one for the others. The product is small as soon as
one of the two is small. If some modes in between are neither learned by the network nor
damped by the smoother, the product has a peak there, and this peak is the spectral gap.
Figure~\ref{fig:splitting}(a) shows it for a trained DeepONet. In practice, the profile is computed by applying the corrector once to each smoother mode.

\paragraph{Trunk or branch.} Next we will try to understand the part responsible for the spectral gap, by using the two-grid structure. Let $\bm{\Pi}_{\mathbf{A}}=\mathbf{T}(\mathbf{T}^{\top}\mathbf{A}\mathbf{T})^{-1}\mathbf{T}^{\top}\mathbf{A}$ be the
$\mathbf{A}$-orthogonal projector onto $\range \mathbf{T}$ of the trunk matrix, and let $\theta_j\in[0,\pi/2]$ be the
angle, in the energy inner product, between the mode $\bm{\varphi}_j$ and the trunk
space, so that $\sin\theta_j=\norm{(\mathbf{I}-\bm{\Pi}_{\mathbf{A}})\bm{\varphi}_j}_{\mathbf{A}}$.

\begin{proposition}[Splitting of the gap profile]\label{prop:split}
Let $\Mb=\mathbf{T}\mathbf{G}$. Then
\begin{equation}\label{eq:split}
  \mathbf{e}_j=(\mathbf{I}-\bm{\Pi}_{\mathbf{A}})\bm{\varphi}_j+\mathbf{d}_j,\qquad \mathbf{d}_j:=(\bm{\Pi}_{\mathbf{A}}-\mathbf{T}\mathbf{G}\mathbf{A})\bm{\varphi}_j\in\range \mathbf{T},
\end{equation}
the two terms are $\mathbf{A}$-orthogonal, and
\begin{equation}\label{eq:twogaps}
  \gamma_j^2=s_j^{2\nu}\bigl(\sin^2\theta_j+\delta_j^2\bigr),
  \qquad \delta_j:=\norm{\mathbf{d}_j}_{\mathbf{A}} .
\end{equation}
In particular,
\begin{equation}\label{eq:floorj}
  \gamma_j\ge|s_j|^{\nu}\sin\theta_j ,
\end{equation}
and $\delta_j=0$ for all $j$ if and only if $\mathbf{G}$ is the Galerkin branch
$(\mathbf{T}^{\top}\mathbf{A}\mathbf{T})^{-1}\mathbf{T}^{\top}$.
\end{proposition}

\begin{pf}
$\mathbf{e}_j=\bm{\varphi}_j-\mathbf{T}\mathbf{G}\mathbf{A}\bm{\varphi}_j$; add and subtract $\bm{\Pi}_{\mathbf{A}}\bm{\varphi}_j$. The first
term is $\mathbf{A}$-orthogonal to $\range \mathbf{T}$ and the second lies in it. If all
$\delta_j$ vanish then $\mathbf{T}\mathbf{G}\mathbf{A}=\bm{\Pi}_{\mathbf{A}}$ on a basis, and $\mathbf{T}$ has full rank. \qed
\end{pf}

We call $|s_j|^{\nu}\sin\theta_j$ the \emph{representation gap} and
$|s_j|^{\nu}\delta_j$ the \emph{branch gap}; Figure~\ref{fig:splitting}(b) shows the
geometry. The first depends on the trunk only, and the second measures how far the
branch is from the Galerkin solve on mode $j$. Both are computable from $(\mathbf{T},\mathbf{G},\mathbf{A})$ and
the smoother, and the larger one tells what to improve. If it is the branch gap, the
branch can be trained further or replaced by the Galerkin solve. If it is the
representation gap, only a better trunk helps, and this holds for nonlinear
correctors too: after smoothing, an error in mode $j$ lies at energy distance
$|s_j|^{\nu}\sin\theta_j$ from $\range \mathbf{T}$, so every corrector with corrections in
$\range \mathbf{T}$, HINTS included (Appendix~\ref{sec:appinstances}), leaves an error at least
as large.

\subsection{The lower bound: what no network can improve}\label{sec:floor}

A better trunk lowers the representation gap, but only down to a bound that depends on
its dimension alone. Let $|s|_{(k)}$ be the $k$-th largest of the moduli
$|s_1|,\dots,|s_n|$, that is, the modulus of the smoothing factor of the $k$-th
slowest mode.

\begin{theorem}[Lower bound over all trunks]\label{thm:floor}
Let $\N:\R^n\to\R^n$ be any corrector, linear or not, with
$\N(\mathbf{r})\in\range \mathbf{T}$ for all $\mathbf{r}$, where $\mathbf{T}\in\R^{n\times p}$. Then there is an
initial error $\mathbf{e}$ with $\norm{\mathbf{e}}_{\mathbf{A}}=1$ whose image $\mathbf{e}^{+}$ after one cycle
satisfies
\begin{equation}\label{eq:floorp}
  \norm{\mathbf{e}^{+}}_{\mathbf{A}}\ge|s|_{(p+1)}^{\nu} .
\end{equation}
For a linear corrector, $\norm{\mathbf{U}}_{\mathbf{A}}\ge|s|_{(p+1)}^{\nu}$, with equality for
the Galerkin branch on a trunk that spans the $p$ slowest smoother modes.
\end{theorem}

\begin{pf}
Let $\mathcal W$ be the $\mathbf{A}$-orthogonal complement of $\range \mathbf{T}$, of dimension
$n-p$. If $\mathbf{S}^{\nu}\mathbf{e}\in\mathcal W$ then, for every $\mathbf{c}\in\range \mathbf{T}$,
$\norm{\mathbf{S}^{\nu}\mathbf{e}-\mathbf{c}}_{\mathbf{A}}\ge\norm{\mathbf{S}^{\nu}\mathbf{e}}_{\mathbf{A}}$. The subspace
$\mathcal V=\{\mathbf{e}:\mathbf{S}^{\nu}\mathbf{e}\in\mathcal W\}$ is the preimage of a subspace of codimension $p$ and
has dimension at least $n-p$. Since $\mathbf{S}$ is self-adjoint in the energy inner product, $\norm{\mathbf{S}^{\nu}\mathbf{e}}_{\mathbf{A}}^{2}=\langle \mathbf{S}^{2\nu}\mathbf{e},\mathbf{e}\rangle_{\mathbf{A}}$, so that $\norm{\mathbf{S}^{\nu}\mathbf{e}}_{\mathbf{A}}^{2}/\norm{\mathbf{e}}_{\mathbf{A}}^{2}$ is the Rayleigh quotient of $\mathbf{S}^{2\nu}$, whose eigenvalues are the $s_j^{2\nu}$. By the Courant--Fischer theorem its maximum over any subspace of dimension $n-p$ is at least the $(p+1)$-th largest of them, $|s|_{(p+1)}^{2\nu}$. In the equality case
$\mathbf{U}=(\mathbf{I}-\bm{\Pi}_{\mathbf{A}})\mathbf{S}^{\nu}$ annihilates the $p$ slowest modes and multiplies the
others by $s_j^{\nu}$. \qed
\end{pf}

\begin{figure}[!ht]
\centering
\includegraphics[width=\textwidth]{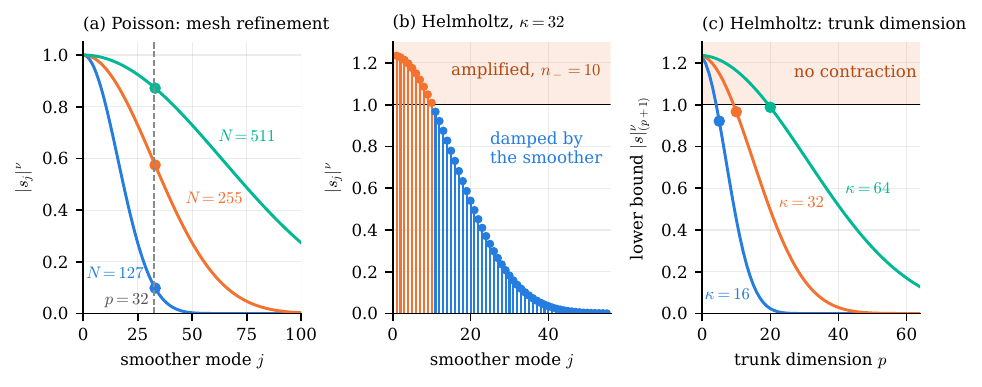}
\caption{The lower bound for $\nu=10$ Jacobi steps. (a) Poisson, $p=32$: the
first mode outside the trunk (dots) sets the bound, which rises under refinement.
(b) Helmholtz, $N=127$: the smoother amplifies the $n_-$ smoothest modes. (c) Bound
against trunk dimension at $\kappa h=1/4$; dots mark $p=n_-$.}
\label{fig:bounds}
\end{figure}

In words, a trunk with $p$ functions can remove at most the $p$ slowest modes, and the
$(p+1)$-th is reduced by the smoother alone. For the Poisson problem with $N=127$,
$p=32$ and $\nu=10$, the first mode left out has the smoothing factor $0.793$, and the
bound is $0.793^{10}\approx0.098$. On finer meshes the same mode looks smoother to the
smoother, and the bound rises to $0.574$ for $N=255$ and $0.872$ for $N=511$
(Figure~\ref{fig:bounds}(a)). Below the bound only a larger trunk or more smoothing
steps help.

This is a statement of Kolmogorov-width type, with classical counterparts. For one
Richardson step with the Galerkin branch it is consistent with the exact two-grid
identity of \citet{fvz2005}, whose constant is governed by $\norm{\mathbf{A}}_2/\lambda_{p+1}$
when the coarse space contains the $p$ lowest eigenvectors. For one symmetrised
smoothing step, the equality case is the optimal coarse space of algebraic multigrid
theory \citep{xuzikatanov2017,brannick2018}.

\begin{remark}[Norm versus spectral radius]
\label{rem:pole}
Theorem~\ref{thm:floor} is a statement about one cycle: some error is reduced by no more
than the factor $|s|_{(p+1)}^{\nu}$. It is not a statement about the spectral radius
$\rho(\mathbf{U})$, which gives the reduction per cycle after many cycles and can be smaller than
the bound for a suitable branch \citep{wonham1967}. The same holds for the condition
$p\ge n_-$ of Corollary~\ref{cor:pminus} below: without it some error is not reduced by
the first cycle, but the iteration may still converge.
\end{remark}

\subsection{Wave problems: what changes for indefinite matrices}\label{sec:indef}

For the Helmholtz equation, the smoother no longer damps all modes: it amplifies the
smoothest ones. This completely changes the role of the network. For diffusion it accelerates an
iteration that already converges; for waves it has to remove modes that would otherwise
grow. The next table summarises what changes.
\begin{center}\small
\begin{tabular}{lll}
\toprule
 & Diffusion ($\mathbf{A}$ positive definite) & Waves ($\mathbf{A}$ indefinite)\\
\midrule
\multicolumn{3}{l}{\emph{Objects}}\\
Norm of the error & energy norm $\norm{\cdot}_{\mathbf{A}}$ & $\norm{\cdot}_{\mathbf{B}^{-1}}$\\
Smoothing factors & $|s_j|<1$ for all modes & $s_j>1$ for $n_-$ modes\\
\midrule
\multicolumn{3}{l}{\emph{Results}}\\
Splitting and lower bound & Proposition~\ref{prop:split}, Theorem~\ref{thm:floor} &
  the same, in the new norm\\
One cycle can contract & for every $p$ & only if $p\ge n_-$\\
Galerkin branch is optimal & on every trunk & on a trunk spanned by smoother modes\\
\midrule
\multicolumn{3}{l}{\emph{Conclusions}}\\
A trunk that is too small & makes the cycle slow & makes some errors grow\\
More smoothing per cycle & always helps & requires a more accurate network\\
\bottomrule
\end{tabular}
\end{center}
For diffusion we assume here that the smoother converges, as damped Jacobi does, and
that the Galerkin branch is used. The last line concerns the error after one cycle; per
smoothing step there is an optimal number of steps also for diffusion \citep{hu2025mionet}. In this subsection $\mathbf{A}$ is symmetric and invertible, $\mathbf{B}$ is symmetric positive definite, $n_-$ is
the number of negative eigenvalues of $\mathbf{A}$, and $\bm{\psi}_1,\dots,\bm{\psi}_n$ are the smoother
modes of Lemma~\ref{lem:modes}. For damped Jacobi and $-u''-\kappa^{2}u=f$, the assumption
on $\mathbf{B}$ means $\kappa h<\sqrt2$, which holds whenever the wave is resolved.

\paragraph{The norm in the analysis changes.} Since $\mathbf{A}$ is indefinite,
$\mathbf{v}^{\top}\mathbf{A}\mathbf{w}$ is not an inner product. We replace it by
$\langle \mathbf{v},\mathbf{w}\rangle_{\mathbf{B}^{-1}}=\mathbf{v}^{\top}\mathbf{B}^{-1}\mathbf{w}$, in which the modes $\bm{\psi}_j$ are
orthonormal; for Jacobi with a constant diagonal this is a multiple of the Euclidean
inner product. The proofs of Section~\ref{sec:profile} and of Theorem~\ref{thm:floor}
use only this orthonormality, so that the results hold as before, with one exception: the
branch that closes the branch gap is no longer the Galerkin branch, as shown below. Let
$\bm{\Pi}_{\mathbf{B}^{-1}}=\mathbf{T}(\mathbf{T}^{\top}\mathbf{B}^{-1}\mathbf{T})^{-1}\mathbf{T}^{\top}\mathbf{B}^{-1}$ be the orthogonal projector onto
$\range \mathbf{T}$ and $\theta_j$ the angle between $\bm{\psi}_j$ and $\range \mathbf{T}$, both in the new
inner product, and let $\mathbf{e}_j=(\mathbf{I}-\Mb \mathbf{A})\bm{\psi}_j$ and
$\gamma_j=|s_j|^{\nu}\norm{\mathbf{e}_j}_{\mathbf{B}^{-1}}$. For $\Mb=\mathbf{T}\mathbf{G}$ the splitting reads
\begin{equation}\label{eq:twogapsB}
  \gamma_j^{2}=s_j^{2\nu}\bigl(\sin^{2}\theta_j+\delta_j^{2}\bigr),
  \qquad\delta_j:=\norm{\mathbf{d}_j}_{\mathbf{B}^{-1}},\quad \mathbf{d}_j:=(\bm{\Pi}_{\mathbf{B}^{-1}}-\mathbf{T}\mathbf{G}\mathbf{A})\bm{\psi}_j ,
\end{equation}
and for every corrector, linear or not, with range in $\range \mathbf{T}$, $\mathbf{T}\in\R^{n\times p}$,
the lower bounds read
\begin{equation}\label{eq:floorB}
  \norm{\mathbf{e}^{+}}_{\mathbf{B}^{-1}}\ge|s_j|^{\nu}\sin\theta_j\quad\text{if $\mathbf{e}=\bm{\psi}_j$},
  \qquad
  \norm{\mathbf{e}^{+}}_{\mathbf{B}^{-1}}\ge|s|_{(p+1)}^{\nu}\quad
  \text{for some $\mathbf{e}$ with $\norm{\mathbf{e}}_{\mathbf{B}^{-1}}=1$} .
\end{equation}
In particular $\norm{\mathbf{U}}_{\mathbf{B}^{-1}}\ge|s|_{(p+1)}^{\nu}$ for a linear corrector.

\paragraph{The smoother amplifies $n_-$ modes.} This is the main difference with diffusion.

\begin{lemma}[Amplified modes]\label{lem:inertia}
The number of smoother modes with $s_j>1$ equals the number $n_-$ of negative
eigenvalues of $\mathbf{A}$, and no mode has $s_j=1$.
\end{lemma}

\begin{pf}
With $\bm{\Psi}=(\bm{\psi}_1,\dots,\bm{\psi}_n)$, \eqref{eq:psimodes} says
$\bm{\Psi}^{\top}\mathbf{A}\bm{\Psi}=\diag(1-s_j)$. By Sylvester's law of inertia, a change of basis
$\mathbf{A}\mapsto\bm{\Psi}^{\top}\mathbf{A}\bm{\Psi}$ preserves the number of positive, negative and zero
eigenvalues. Hence $1-s_j<0$ for exactly $n_-$ modes, and $1-s_j\ne0$ for all $j$ because
$\mathbf{A}$ is invertible. \qed
\end{pf}

We call the modes with $s_j>1$ \emph{amplified}. The smoother increases them by the
factor $s_j^{\nu}$ in every cycle, and only the network can remove them. This gives two
conditions on the trunk: it must be large enough to contain them, and accurate enough to
compensate for their growth.

\begin{corollary}[Conditions on the trunk]\label{cor:pminus}
Let the corrector have its range in $\range \mathbf{T}$ with $\mathbf{T}\in\R^{n\times p}$.
\begin{enumerate}[leftmargin=2.2em,label=(\roman*)]
  \item If $p<n_-$, there is an error that one cycle does not reduce in
  $\norm{\cdot}_{\mathbf{B}^{-1}}$, whatever the corrector, linear or not.
  \item If one cycle reduces every error in $\norm{\cdot}_{\mathbf{B}^{-1}}$, then
  every amplified mode satisfies $\sin\theta_j<s_j^{-\nu}$, and for a linear
  corrector
  \begin{equation}\label{eq:accuracy}
    \norm{\mathbf{e}_j}_{\mathbf{B}^{-1}}<s_j^{-\nu}\qquad\text{for all $j$ with $s_j>1$.}
  \end{equation}
\end{enumerate}
\end{corollary}

\begin{pf}
(i) By Lemma~\ref{lem:inertia} at least $n_-$ of the $|s_j|$ exceed one, so
$|s|_{(p+1)}>1$ when $p<n_-$, and \eqref{eq:floorB} gives an error
of norm one whose image has norm at least $|s|_{(p+1)}^{\nu}>1$. (ii) Apply
the first bound of \eqref{eq:floorB} and the splitting \eqref{eq:twogapsB} to
$\mathbf{e}=\bm{\psi}_j$, which has norm one. \qed
\end{pf}

The first condition says that one cycle can contract in norm only if $p\ge n_-$
(Figure~\ref{fig:bounds}(b),(c)). For the model problem $n_-\approx\kappa/\pi$, and in $d$
dimensions $n_-$ grows like $\kappa^{d}$. The trunk therefore has to grow with the
wavenumber, however coarse or fine the mesh is. 

The second condition says that the network must compensate for the growth caused by the
smoother. In Figure~\ref{fig:bounds}(b), $\nu=10$ smoothing steps multiply the most
amplified mode by $1.23$, and $\nu=50$ steps multiply it by $2.87$. Suppose that the
network halves this mode. The cycle then multiplies it by $0.62$ for $\nu=10$, but by
$1.43$ for $\nu=50$: with more smoothing the same network no longer gives a contraction.
More smoothing damps the oscillatory modes better, but it requires a more accurate network
on the amplified ones. This is consistent with the observation of
\citet{zhang2024hints} that more smoothing is not always beneficial.

\paragraph{The Galerkin branch needs a good trunk.} For a given trunk, the network can
only subtract from the error $\mathbf{v}$ an element of $\range \mathbf{T}$. The best choice is the closest
one, that is, the orthogonal projection of $\mathbf{v}$ onto $\range \mathbf{T}$. We call a branch
\emph{optimal} if it gives this projection for every $\mathbf{v}$; the branch gap is then zero.
For diffusion the projection in the energy norm is $\mathbf{T}(\mathbf{T}^{\top}\mathbf{A}\mathbf{T})^{-1}\mathbf{T}^{\top}\mathbf{A}\mathbf{v}$. It
needs only the residual $\mathbf{A}\mathbf{v}$, and it is the Galerkin branch, on every trunk. For waves
the projection is $\bm{\Pi}_{\mathbf{B}^{-1}}\mathbf{v}$, which needs the error itself. The optimal branch is
then
\begin{equation}\label{eq:idealbranch}
  \mathbf{G}=(\mathbf{T}^{\top}\mathbf{B}^{-1}\mathbf{T})^{-1}\mathbf{T}^{\top}\mathbf{B}^{-1}\mathbf{A}^{-1} .
\end{equation}
It contains $\mathbf{A}^{-1}$ and is not practical. The Galerkin branch is still computable, but
in general it is not optimal, and it may not even exist. A trunk spanned by smoother modes is called \emph{invariant}, because the smoother maps it into itself.

\begin{proposition}[Galerkin branch on an invariant trunk]\label{prop:invariant}
Let $\range \mathbf{T}=\operatorname{span}\{\bm{\psi}_j:j\in J\}$ for a set $J$ of $p$
smoother modes. Then $\mathbf{T}^{\top}\mathbf{A}\mathbf{T}$ is nonsingular and the Galerkin branch
$\mathbf{G}=(\mathbf{T}^{\top}\mathbf{A}\mathbf{T})^{-1}\mathbf{T}^{\top}$ satisfies $\mathbf{T}\mathbf{G}\mathbf{A}=\bm{\Pi}_{\mathbf{B}^{-1}}$. If $J$ consists of the
$p$ modes of largest $|s_j|$, the Galerkin cycle attains the lower bound \eqref{eq:floorB},
$\norm{\mathbf{U}}_{\mathbf{B}^{-1}}=\rho(\mathbf{U})=|s|_{(p+1)}^{\nu}$.
\end{proposition}

\begin{pf}
$\mathbf{T}\mathbf{G}\mathbf{A}$ depends only on $\range \mathbf{T}$, so take $\mathbf{T}=(\bm{\psi}_j)_{j\in J}$. Let
$\mathbf{v}=\sum_ja_j\bm{\psi}_j$. By \eqref{eq:psimodes}, $\bm{\psi}_i^{\top}\mathbf{A}\mathbf{v}=(1-s_i)a_i$ and
$\mathbf{T}^{\top}\mathbf{A}\mathbf{T}=\diag(1-s_j)_{j\in J}$, which is nonsingular by Lemma~\ref{lem:inertia}. The
Galerkin branch divides by $1-s_i$ and recovers $a_i$ exactly, so that
$\mathbf{T}\mathbf{G}\mathbf{A}\mathbf{v}=\sum_{j\in J}a_j\bm{\psi}_j=\bm{\Pi}_{\mathbf{B}^{-1}}\mathbf{v}$. The cycle thus removes the modes in $J$ and
multiplies the others by $s_j^{\nu}$. If $J$ contains the $p$ largest $|s_j|$, the largest
remaining factor is $|s|_{(p+1)}^{\nu}$. \qed
\end{pf}

\paragraph{What this means for the method.} The method is the same as for diffusion: train
the trunk first, then use the Galerkin branch. What changes is how much depends on the
trunk.
\begin{itemize}[leftmargin=1.6em,itemsep=1pt,topsep=3pt]
  \item \emph{Its size.} The trunk needs at least $n_-$ functions, one for each amplified
  mode. With fewer functions, no branch makes the cycle contract.
  \item \emph{Its accuracy.} The trunk should be close to the span of the modes with the
  largest $|s_j|$. The Galerkin branch is optimal on that span
  (Proposition~\ref{prop:invariant}), but not on an arbitrary trunk.
  \item \emph{The distance to resonance.} The Galerkin branch divides by $1-s_j$. When
  $\kappa^{2}$ is close to an eigenvalue of the Laplacian, one of these numbers is almost
  zero, and the division magnifies the small errors of a trained trunk. The cycle should
  then be used as a preconditioner for GMRES and not as a standalone solver (Section~\ref{sec:krylov}).
\end{itemize}

\subsection{Training objectives for the trunk and for the branch}\label{sec:objectives}

The analysis tells what each part of the network should learn: the trunk should make the
representation gaps small, and the branch should make the branch gaps small. In this
subsection we define one training objective for each.

The definitions are the same for diffusion and for waves. Only the inner product
$\langle \mathbf{v},\mathbf{w}\rangle_{\mathbf{M}}=\mathbf{v}^{\top}\mathbf{M}\mathbf{w}$ differs: $\mathbf{M}=\mathbf{A}$ for diffusion and $\mathbf{M}=\mathbf{B}^{-1}$ for waves.
We sum the splitting \eqref{eq:twogaps}, respectively \eqref{eq:twogapsB}, over all modes:
\begin{equation}\label{eq:frobmodes}
  \sum_j\gamma_j^{2}
  =\underbrace{\sum_js_j^{2\nu}\sin^{2}\theta_j}_{\text{trunk only}}
  +\underbrace{\sum_js_j^{2\nu}\delta_j^{2}}_{\text{branch, for a given trunk}} .
\end{equation}
The left-hand side is the mean squared error after one cycle, when the coefficients of
the initial error in the smoother modes are random, uncorrelated and of unit variance.

\begin{definition}[Trunk objective and branch objective]\label{def:objectives}
The \emph{trunk objective} and, for a given trunk, the \emph{branch objective} are
\begin{equation}\label{eq:gobjh}
  L(\mathbf{T})=\frac{\sum_js_j^{2\nu}\sin^{2}\theta_j}{\sum_js_j^{2\nu}},
  \qquad
  J_{\mathbf{T}}(\mathbf{G})=\frac{\sum_js_j^{2\nu}\delta_j^{2}}{\sum_js_j^{2\nu}} .
\end{equation}
\end{definition}

\paragraph{Training the trunk.} The trunk is trained by minimising $L$. The weights
$s_j^{2\nu}$ direct the training to the modes that the smoother leaves. The objective has
two useful properties (Proposition~\ref{prop:trunkobj}). First, it needs no branch, no
solution data and no solve with $\mathbf{A}$, because
\begin{equation}\label{eq:gobjtrace}
  L(\mathbf{T})=1-\frac{\operatorname{tr}\bigl((\mathbf{T}^{\top}\mathbf{M}\mathbf{T})^{-1}\,\mathbf{T}^{\top}\mathbf{M}\mathbf{S}^{2\nu}\mathbf{T}\bigr)}
              {\operatorname{tr}\mathbf{S}^{2\nu}} .
\end{equation}
Second, its minimum is attained when the trunk spans the $p$ modes with the largest
$|s_j|$, which is the trunk that attains the lower bound of Section~\ref{sec:floor}.

\paragraph{Choosing the branch.} The trunk is now fixed. The branch objective is zero for
the optimal branch of Section~\ref{sec:indef}. For diffusion this is the Galerkin branch,
and there is nothing to train. For waves the optimal branch contains $\mathbf{A}^{-1}$, and there
are two options. The first is to use the Galerkin branch all the same: it is optimal if
the trunk is spanned by smoother modes (Proposition~\ref{prop:invariant}, and
Proposition~\ref{prop:normal} for complex problems), and hence a good choice if the trunk
is well trained. The second is to train the branch on $J_{\mathbf{T}}$, starting from the Galerkin
branch. This problem is convex in $\mathbf{G}$ and needs no solve with $\mathbf{A}$
(Proposition~\ref{prop:branchobj}).

\paragraph{Why trunk and branch can be trained separately.} The first sum in
\eqref{eq:frobmodes} does not depend on the branch, and the second can be made zero for
every trunk. Minimising $L$ first and $J_{\mathbf{T}}$ afterwards therefore minimises the whole
sum, and the resulting cycle attains the lower bound, $\norm{\mathbf{U}}_{\mathbf{M}}=|s|_{(p+1)}^{\nu}$
(Corollary~\ref{cor:separate}). In Section~\ref{sec:exp} we train the trunk on $L$ and take the
Galerkin branch; a branch trained on $J_{\mathbf{T}}$ is tested in Appendix~\ref{sec:appsplit}. For
diffusion it gives the trunk-basis method of \citet{kopanicakova2025deeponet}, on a trunk
trained for it.

The sum in \eqref{eq:frobmodes} is the squared Frobenius norm of $\mathbf{U}$ in the inner product
of $\mathbf{M}$. Such norms have been used to train sparse multigrid prolongations
\citep{katrutsa2020,greenfeld2019}. What we add is the splitting into a trunk part and a
branch part, and the identification of the minimiser. The proofs are in
Appendix~\ref{sec:appobj}, in a setting that includes complex matrices and other
smoothers.

\begin{remark}[Limitations of the objectives]\label{rem:objlimits}
First, $L$ is a sum over the modes and the lower bound concerns the largest term:
when a few smoothing factors dominate, a trunk can make $L$ small and still miss
modes that determine the norm. Second, when the smoother is not normal, the
minimiser of $L$ is spanned by singular vectors, whereas the Galerkin branch is
exact on a trunk spanned by eigenvectors (Remark~\ref{rem:twotrunks}). Third, $L$
does not contain the coarse matrix $\mathbf{T}^{\top}\mathbf{A}\mathbf{T}$: near a resonance a small $L$ does not
guarantee an accurate Galerkin solve (Section~\ref{sec:indef}).

\end{remark}

\section{Numerical experiments}\label{sec:exp}

The analysis of Section~\ref{sec:modal} makes predictions that can be tested. No trained
network can bring the norm of one cycle below the lower bound. The gap profile shows
which modes a given network misses, and whether its trunk or its branch is responsible.
A trunk trained on the trunk objective should reach the bound. In this section we train
networks for diffusion and Helmholtz problems in one and two dimensions, compare them with
these predictions, and then use the trained trunks for a whole range of wavenumbers and
inside a Krylov method. The experiments are organised around five research questions,
with one subsection for each.
\begin{itemize}[leftmargin=2.6em,itemsep=1pt,topsep=3pt]
  \item[Q1.] \emph{Which modes does a DeepONet trained end to end learn, and is
  it limited by its trunk or by its branch?} (Section~\ref{sec:results})
  \item[Q2.] \emph{Does a trunk trained on the trunk objective reach the lower
  bound?} (Section~\ref{sec:galerkin})
  \item[Q3.] \emph{How do the trunk objective, end-to-end training and no
  training compare as the wavenumber grows?} (Section~\ref{sec:helm})
  \item[Q4.] \emph{Can one trunk serve a range of wavenumbers?}
  (Section~\ref{sec:kparam})
  \item[Q5.] \emph{Is the cycle a good preconditioner, also near resonance?}
  (Section~\ref{sec:krylov})
\end{itemize}
All experiments share the following problems, networks and measures of performance.

\paragraph{Model problems.} We consider two equations on $\Omega=(0,1)^{d}$, $d=1,2$,
\begin{equation}\label{eq:pdes}
  -\nabla\cdot(k\nabla u)=f\quad\text{(diffusion)},\qquad
  -\Delta u-\kappa^{2}\eta^{2}u=f\quad\text{(Helmholtz)},
\end{equation}
discretised by second-order finite differences with mesh width $h$. The first describes
steady diffusion in a medium of conductivity $k$; for $k=1$ it is the Poisson equation. The
second describes time-harmonic
acoustic waves of wavelength $2\pi/\kappa$ in a medium of refractive index $\eta$; the
smoother amplifies the modes that are longer than this wavelength. The particular cases are
the following.
\begin{center}\small
\setlength{\tabcolsep}{5pt}
\begin{tabular}{llllll}
\toprule
Equation & $d$ & coefficients & boundary conditions & mesh & used in\\
\midrule
Diffusion & 1 & $k=1$ & Dirichlet & $N=63$ & Section~\ref{sec:results}\\
          & 1, 2 & variable $k$; $k=1$ & Dirichlet & $63$; $31\times31$ & Appendix~\ref{sec:apppoisson}\\
\midrule
Helmholtz & 1 & $\eta=1$, $\kappa=16,32,64$ & Dirichlet; Sommerfeld at $x=1$ & $\kappa h=1/4$ & Sections~\ref{sec:galerkin}, \ref{sec:helm}\\
          & 2 & $\eta=1$, $\kappa=12$ & Dirichlet; absorbing on all sides & $31\times31$; $32\times32$ & Sections~\ref{sec:galerkin}, \ref{sec:helm}\\
          & 1 & variable $\eta$, $\kappa\in[16,32]$ & Dirichlet; Sommerfeld for $\eta=1$ & $127$; $128$ points & Sections~\ref{sec:kparam}, \ref{sec:krylov}\\
\bottomrule
\end{tabular}
\end{center}
Here $N$ is the number of interior points in one dimension. Dirichlet conditions keep the
energy of a wave in the domain, which then resonates at certain wavenumbers. Sommerfeld and
absorbing conditions, $\nabla u\cdot\mathbf{n}=i\kappa u$ with $\mathbf{n}$ the outward normal,
let the waves leave and make $\mathbf{A}$ complex symmetric.

\paragraph{Smoother and networks.} The smoother is damped Jacobi with $\omega=2/3$ in one
dimension and $4/5$ in two, and $\nu=10$. The trunk is a network $d\to128\to128\to p$ on
the coordinates, with $\tanh$ activation unless stated, multiplied by a boundary factor,
$x(1-x)$ in one dimension, where Dirichlet conditions hold. The branch is either the
Galerkin branch, or a linear branch whose sensors are the mesh nodes, so that
$\Mb=\mathbf{T}\mathbf{W}$. The trunk objective is evaluated exactly, without forming a
matrix. Its evaluation and the implementation are described in Appendix~\ref{sec:appimpl}.

\paragraph{Measures of performance.} We report the \emph{norm of one cycle}, to be compared
with the lower bound, and the convergence factor $\rho(\mathbf{U})$ or iteration counts. The
norm is the energy norm for diffusion, that of $\mathbf{B}^{-1}$ for real Helmholtz
problems, and the Euclidean one for complex problems. The \emph{floor} of a trunk,
$\norm{(\mathbf{I}-\bm{\Pi}_{\mathbf{T}})\mathbf{S}^{\nu}}$, is the smallest norm of one cycle that a
linear branch can reach on it; it is never below the lower bound. A mode is
\emph{learned} if the corrector error $\norm{\mathbf{e}_j}_{\mathbf{A}}$ is at most $\tfrac12$, and
\emph{representable} if $\sin\theta_j\le\tfrac12$.

\subsection{Correctors trained end to end}\label{sec:results}
\suppressfloats[t]

\paragraph{What we look for.} Networks of this kind are usually trained end to end: trunk
and branch together, on a loss that does not contain the smoother. According to
Section~\ref{sec:profile}, the gap profile should then be small on the modes that the network
has learned, follow the smoother on the oscillatory ones, and peak in between. The
splitting \eqref{eq:twogaps} should tell whether the trunk or the branch causes the peak.

\paragraph{Experiment.} We train DeepONets with a linear branch and a $\tanh$ or a ReLU
trunk, $p=32$, on the diffusion problem. With $\mathbf{u}=\mathbf{A}^{-1}\mathbf{f}$, the loss is
\[
  \mathbb E\norm{\mathbf{A}^{q/2}(\Mb \mathbf{f}-\mathbf{u})}_2^2,\qquad
  q=0\ \text{(error)},\quad q=1\ \text{(energy)},\quad q=2\ \text{(residual)}.
\]
The original HINTS uses the error loss, in relative form \citep{zhang2024hints};
\citet{wu2026reliable} compare it with the residual loss. The energy loss is the Ritz
functional, whose minimiser on a fixed trunk is the Galerkin branch. We use Adam
\citep{kingma2015adam} with step $10^{-3}$, $10^5$ steps, minibatches of $32$ white-noise
right-hand sides, and three seeds.

\begin{table}[!ht]
\centering\small
\caption{DeepONets trained end to end, $\nu=10$. Learned modes, $\rho(\mathbf{U})$ and
$\max_j\gamma_j$: medians over three seeds. Largest representation gap and branch
gap, with their mode, and representable modes: seed 0.}
\label{tab:exp}
\setlength{\tabcolsep}{4.5pt}
\begin{tabular}{llcccccc}
\toprule
Trunk & Loss & learned & $\rho(\mathbf{U})$ & $\max_j\gamma_j$ & repr.\ gap & branch gap & repr.\\
\midrule
$\tanh$ & error    & 8  & 0.517 & 0.516 & 0.157 (13) & 0.514 (9)  & 13\\
        & energy   & 18 & 0.046 & 0.041 & 0.006 (17) & 0.023 (5)  & 24\\
        & residual & 23 & 0.053 & 0.144 & 0.006 (16) & 0.221 (10) & 28\\
\midrule
ReLU    & error    & 14 & 0.108 & 0.108 & 0.085 (9)  & 0.022 (7)  & 16\\
        & energy   & 31 & 0.019 & 0.038 & 0.017 (7)  & 0.033 (7)  & 31\\
        & residual & 2  & 0.847 & 0.779 & 0.600 (7)  & 0.594 (3)  & 3\\
\bottomrule
\end{tabular}
\end{table}

\begin{figure}[!ht]
\centering
\includegraphics[width=0.92\textwidth]{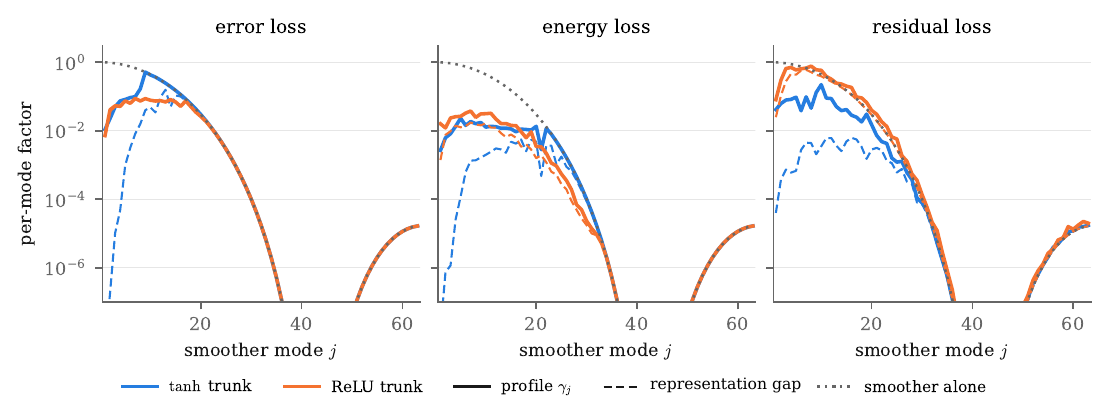}
\caption{Gap profiles of the correctors of Table~\ref{tab:exp} (solid, seed 0),
representation gap of their trunk (dashed) and smoother alone (dotted). The distance between
a solid and a dashed line of the same colour is due to the branch.}
\label{fig:trained}
\end{figure}

\paragraph{Observations.} Figure~\ref{fig:trained} and Table~\ref{tab:exp} show three things.
\begin{itemize}[leftmargin=1.6em,itemsep=1pt,topsep=3pt]
  \item \emph{The peak is where the theory puts it.} The networks reduce the smooth modes,
  and the profile rejoins that of the smoother where learning stops. The error loss with the
  $\tanh$ trunk is the clearest case: the last learned mode is the eighth, and the peak is at
  the ninth. Its height, $0.52$, is also the convergence factor of the cycle.
  \item \emph{With the $\tanh$ trunk the branch is responsible.} For every loss the solid line
  is well above the dashed one: the trunk contains the smooth modes, but the branch does
  not use it well. With the ReLU trunk there is no such rule; for the residual loss the trunk
  itself has degenerated and represents only three modes.
  \item \emph{No loss is best for both trunks.} The residual loss gives a good cycle with the
  $\tanh$ trunk and the worst one with the ReLU trunk.
\end{itemize}

\paragraph{Answer to Q1.} A DeepONet trained end to end learns the smooth modes, and the
cycle is limited by those that it learns too late or not accurately enough. This is the
spectral gap of the theory, and the gap profile locates it. With a smooth trunk the limit is
the branch and not the trunk. The splitting then also gives the remedy: a Galerkin solve
closes the branch gap without any training. What the theory does not predict is which loss
works best, and the experiments give no general rule. This suggests a loss that contains
the smoother, which we test next.

\subsection{Trunks trained on the trunk objective}\label{sec:galerkin}

\paragraph{What we look for.} We now train the trunk alone, on the trunk objective
\eqref{eq:gobjh}, and take the Galerkin branch. The theory makes three predictions. The best
trunk removes the $p$ slowest modes and attains the lower bound. One cycle contracts only if
$p\ge n_-$ (Corollary~\ref{cor:pminus}). For complex problems, whose smoother is not normal,
the trunk can still be optimal, but the Galerkin branch is not
(Remark~\ref{rem:twotrunks}).

\paragraph{Experiment.} We use Adam with step $10^{-3}$ and $10^{5}$ steps ($5\cdot10^{4}$ for
$N=255$ and in two dimensions, $3\cdot10^{4}$ with absorbing boundaries). For a single matrix
the best trunk could be computed without a network, by subspace iteration, a randomised
range finder \citep{halko2011}, or in the spirit of adaptive and bootstrap algebraic multigrid
\citep{brezina2005asa,brandt2011bamg}. A network is useful because its trunk consists of
functions, which can be used on other meshes (Appendix~\ref{sec:apppoisson}) and for other
wavenumbers (Section~\ref{sec:kparam}). Here we test whether it finds the best trunk at all.

\begin{figure}[!ht]
\centering
\includegraphics[width=\textwidth]{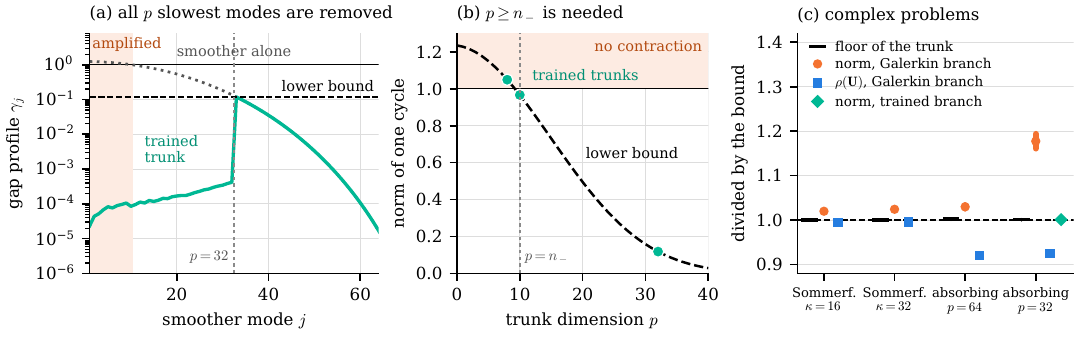}
\caption{Trained trunks for Helmholtz problems. (a), (b) Dirichlet conditions, $d=1$,
$\kappa=32$, Galerkin branch: gap profile for $p=32$, and norm of one cycle for $p=8$, $10$ and
$32$. (c) Complex problems of Table~\ref{tab:master}, divided by the lower bound; trained
branch: Appendix~\ref{sec:appsplit}.}
\label{fig:trunk}
\end{figure}

\begin{table}[!ht]
\centering\small
\caption{Trunks trained on the trunk objective, with the Galerkin branch.
Ranges over two seeds; absorbing problem with $p=32$: eight seeds. $n_-$: number
of amplified modes, $|s_j|>1$.}
\label{tab:master}
\setlength{\tabcolsep}{4.5pt}
\begin{tabular}{llcccccc}
\toprule
 & & & & & floor of & \multicolumn{2}{c}{Galerkin cycle}\\
Problem & size & $p$ & $n_-$ & bound & the trunk & norm & $\rho(\mathbf{U})$\\
\midrule
Helmholtz 1D, $\kappa=16$      & $N=63$   & 16 & 5  & 0.1015 & 0.1015 & 0.1015 & 0.1015\\
\quad$\kappa=32$               & $N=127$  & 32 & 10 & 0.1184 & 0.1184 & 0.1184 & 0.1184\\
\quad$\kappa=64$               & $N=255$  & 64 & 20 & 0.1276 & 0.1276 & 0.1276 & 0.1276\\
\quad$\kappa=64$               & $N=255$  & 32 & 20 & 0.7064 & 0.7064 & 0.7064 & 0.7064\\
Sommerfeld 1D, $\kappa=16$     & $N=64$   & 16 & 5  & 0.1182 & 0.1182 & 0.1205--0.1206 & 0.1176\\
\quad$\kappa=32$               & $N=128$  & 32 & 10 & 0.1275 & 0.1275 & 0.1304--0.1308 & 0.1270\\
Helmholtz 2D, $\kappa=12$      & $31\times31$ & 32 & 8  & 0.4905 & 0.4905 & 0.4905 & 0.4905\\
absorbing 2D, $\kappa=12$      & $32\times32$ & 32 & 10 & 0.6476 & 0.6477--0.6486 & 0.752--0.773 & 0.597--0.600\\
                               & $32\times32$ & 64 & 10 & 0.2816 & 0.2820--0.2825 & 0.289--0.291 & 0.259\\
\bottomrule
\end{tabular}
\end{table}

\paragraph{Observations.}
\begin{itemize}[leftmargin=1.6em,itemsep=1pt,topsep=3pt]
  \item \emph{The bound is reached.} The trained trunk removes all of the $p$ slowest modes,
  the amplified ones included, and the profile jumps back to that of the smoother at mode
  $p+1$ (Figure~\ref{fig:trunk}(a)). For the real Helmholtz problems the norm and the spectral
  radius agree with the bound to four digits (Table~\ref{tab:master}). The same holds for
  diffusion in two dimensions and with a variable coefficient
  (Appendix~\ref{sec:apppoisson}).
  \item \emph{The trunk dimension decides.} With $n_-=10$ amplified modes, the best trunk with
  $p=8$ does not give a contraction, and with $p=10$ it gives only a weak one
  (Figure~\ref{fig:trunk}(b)). In practice $p$ should exceed $n_-$ with a margin.
  \item \emph{With absorbing boundaries the trunk is optimal and the Galerkin branch is not}
  (Figure~\ref{fig:trunk}(c)). The floor of the trunk is within about $0.3\%$ of the bound, but
  the norm of the cycle is $2$ to $3\%$ above it in three cases and $16$ to $19\%$ in the
  fourth. The convergence factor stays below the bound. This norm is sensitive to the last
  steps of the training: one further run with almost the same floor ended with a norm of
  $1.18$ and $\rho(\mathbf{U})=0.606$.
  \item \emph{The objective should be evaluated exactly.} If it is sampled on minibatches of
  $128$ vectors, the floor stays within $0.6\%$ of the bound, but the Galerkin norm is up to
  $21\%$ above it in one dimension, and $2.4$ instead of $0.966$ for $\kappa=32$ and $p=10$. For
  these $p$ exact evaluation is not more expensive (Appendix~\ref{sec:appimpl}).
\end{itemize}

\paragraph{Answer to Q2.} Yes. A small network trained on the trunk objective finds the best
possible trunk, for diffusion and for waves. With the Galerkin branch the cycle is then as
good as the theory allows whenever the matrix is real; the one exception is a bound so small
that the training does not resolve it (Appendix~\ref{sec:apppoisson}). For complex problems the
Galerkin branch loses something in norm and nothing in convergence factor, as predicted. The
remedy is again given by the theory: a branch trained on the branch objective brings the
norm down to the floor (Appendix~\ref{sec:appsplit}). Beyond that, only a larger trunk or more
smoothing can help.

\subsection{Comparison with end-to-end training}\label{sec:helm}

\paragraph{What we look for.} The number of amplified modes grows with the wavenumber, and the
trunk must contain all of them accurately enough, see \eqref{eq:accuracy}. The trunk objective
gives them the largest weights. A loss without the smoother does not tell the network which
modes these are, and we expect it to miss some of them as $\kappa$ grows, even if $p\ge n_-$.

\paragraph{Experiment.} We compare three ways to obtain a trunk, with the same network: the
trunk objective, end-to-end training on the error or the residual loss, and no training. The
right-hand sides for end-to-end training are minibatches of $128$ samples of a Gaussian random
field with correlation length $0.1$, as in \citet{kopanicakova2025deeponet}. The untrained trunk
has weights and biases uniform in $\pm m^{-1/2}$, with $m$ the number of inputs of the layer; we
drop its singular directions below a relative tolerance of $10^{-8}$, $10^{-10}$ or $10^{-12}$ and
show the best of the three. To separate trunk and branch, we also replace the trained branch by
the Galerkin branch on the same trunk, which is the method of
\citet{kopanicakova2025deeponet} applied to our network.

\begin{figure}[!ht]
\centering
\includegraphics[width=\textwidth]{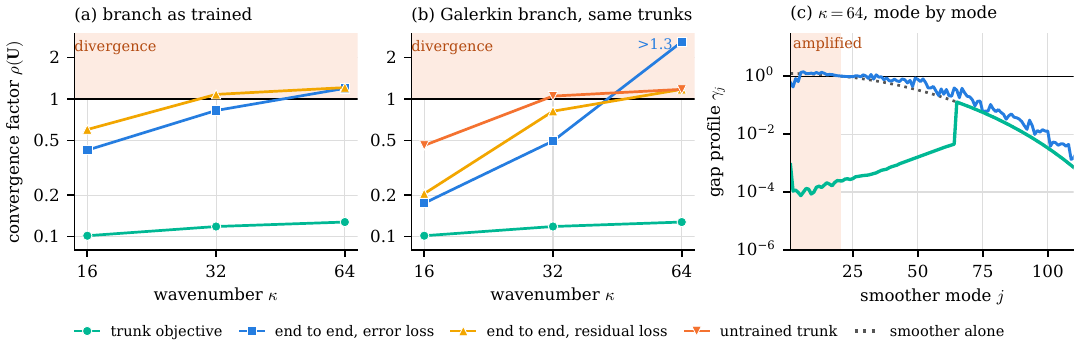}
\caption{Helmholtz problem with Dirichlet conditions, $d=1$. (a), (b) Convergence factor
against the wavenumber, with $p=\kappa$ (Table~\ref{tab:helmtrain}, mean over the seeds; the
point at the top edge stands for values between $1.3$ and $15$). (c) Gap profiles for $\kappa=64$: one network trained end to end on the error
loss, and one trunk trained on the trunk objective.}
\label{fig:helmtrain}
\end{figure}

\begin{table}[!ht]
\centering\small
\caption{Convergence factor $\rho(\mathbf{U})$ for the trunk objective with the
Galerkin branch (Table~\ref{tab:master}), for an untrained trunk with the Galerkin
branch (ten seeds), and for end-to-end training on two losses (two seeds). `Modes
met': amplified modes removed to the accuracy \eqref{eq:accuracy}, smallest over the
seeds. `Galerkin on its trunk': the trained branch is replaced by the Galerkin
branch. Values above one mean divergence. The bound is on the norm; $\rho(\mathbf{U})$ can lie
below it.}
\label{tab:helmtrain}
\setlength{\tabcolsep}{2.9pt}\footnotesize
\begin{tabular}{llccccccccccc}
\toprule
 & & & trunk & un- & & \multicolumn{3}{c}{end to end, error loss} & & \multicolumn{3}{c}{end to end, residual loss}\\
\cmidrule{7-9}\cmidrule{11-13}
 & & & objective & trained & & & modes & Galerkin on & & & modes & Galerkin on\\
Problem & $\kappa$ & bound & $\rho(\mathbf{U})$ & $\rho(\mathbf{U})$ & & $\rho(\mathbf{U})$ & met & its trunk & & $\rho(\mathbf{U})$ & met & its trunk\\
\midrule
1D Dirichlet  & 16 & 0.1015 & 0.1015       & 0.43--0.49 & & 0.39--0.46 & 5/5   & 0.16--0.19 & & 0.59--0.61 & 5/5   & 0.20--0.21\\
              & 32 & 0.1184 & 0.1184       & 1.01--1.09 & & 0.82--0.83 & 10/10 & 0.46--0.53 & & 1.08       & 7/10  & 0.80--0.83\\
              & 64 & 0.1276 & 0.1276       & 1.17--1.18 & & 1.19--1.20 & 6/20  & $>1.3$     & & 1.21       & 4/20  & 1.17--1.18\\
1D Sommerfeld & 16 & 0.1182 & 0.1176       & 0.49--0.56 & & 0.43--0.54 & 5/5   & 0.20       & & 0.59--0.66 & 5/5   & 0.22--0.25\\
2D Dirichlet  & 12 & 0.4905 & 0.4905       & 0.60--0.64 & & 0.57--0.60 & 8/8   & 0.58--0.60 & & 0.61--0.63 & 8/8   & 0.58--0.60\\
2D absorbing  & 12 & 0.6476 & 0.597--0.600 & 0.83--1.37 & & 0.60--0.61 & 10/10 & 0.60--0.61 & & 0.91       & 10/10 & 0.73\\
\bottomrule
\end{tabular}
\end{table}

\paragraph{Observations.}
\begin{itemize}[leftmargin=1.6em,itemsep=1pt,topsep=3pt]
  \item \emph{Only the trunk objective is robust in the wavenumber.} With $p$ proportional to
  $\kappa$ its convergence factor stays between $0.10$ and $0.13$. End-to-end training
  degrades, and at $\kappa=64$ every run diverges (Figure~\ref{fig:helmtrain}(a)).
  \item \emph{The reason is the missed modes.} At $\kappa=64$ at most $6$ of the $20$ amplified
  modes are removed accurately enough; the others grow as with the smoother alone
  (Figure~\ref{fig:helmtrain}(c)). With the error loss the trunk has collapsed: only $11$ to $16$ of its $64$
  functions are numerically independent. A Galerkin branch therefore helps at $\kappa=16$ and
  $32$, but cannot repair the cycle at $\kappa=64$ (Figure~\ref{fig:helmtrain}(b)).
  \item \emph{An untrained trunk is no substitute in one dimension}, where it diverges from
  $\kappa=32$ on. In two dimensions with Dirichlet conditions it is almost as good as
  end-to-end training, in line with \citet{oh2026trunk}; there most of the effect comes from
  the Galerkin solve. With absorbing boundaries it converges slowly or diverges, depending on
  the seed, where the trained trunk gives $0.60$ (Figure~\ref{fig:waves}).
  \item \emph{Loss and data do not change the picture.} The residual loss is never better than the
  error loss here, unlike in Section~\ref{sec:results} and in \citet{wu2026reliable}: its
  gradient on mode $j$ scales with the square of the eigenvalue of $\mathbf{A}$, so that the modes
  near a resonance are learned last. This is a false fixed point in the sense of
  \citet{wu2026reliable}. White-noise data change the results of the error loss little and make
  those of the residual loss worse.
\end{itemize}

\paragraph{Answer to Q3.} The objective matters more than the architecture. The same network
gives a cycle whose convergence does not depend on the wavenumber when its trunk is trained on
the trunk objective, and a divergent one at high wavenumber when it is trained end to end. This
agrees with the theory: the trunk is large enough, but the accuracy condition
\eqref{eq:accuracy} fails, because nothing in the loss or in the data tells the network which
modes the smoother amplifies.

\subsection{A single trunk for a range of wavenumbers}\label{sec:kparam}

\paragraph{What we look for.} The lower bound holds for each wavenumber separately. Can one trunk
attain it for all of them, if only the Galerkin solve is repeated? For the Dirichlet problem in a
constant medium this is immediate, since the smoother modes are the same sine functions for every
$\kappa$. In a heterogeneous medium the modes depend on $\kappa$, and the trunk may need $\kappa$ as
an input. We also expect isolated peaks of the norm near resonances, even for an optimal trunk,
because the Galerkin solve is then sensitive to small errors (Section~\ref{sec:indef}).

\paragraph{Experiment.} We use three heterogeneous media with Dirichlet conditions, a smooth
one, $\eta^{2}=1+\tfrac12\sin2\pi x$, and two layered ones, $\eta^{2}=1$ for $x<\tfrac12$ and
$\eta^{2}=2.25$ or $\eta^{2}=9$ beyond, with an interface at which waves are partly reflected; and
the constant medium with the Sommerfeld condition. In all of them $p=32$, with $5$ to $12$
amplified modes, and $10$ to $20$ for the strong contrast. We compare a trunk with input $x$,
trained at $\kappa=24$ only, with a trunk with input $(x,\kappa)$, trained on wavenumbers drawn
uniformly from $[16,32]$, four per step ($10^5$ steps). Both are evaluated at $81$ equispaced
wavenumbers.

\begin{figure}[!ht]
\centering
\includegraphics[width=\textwidth]{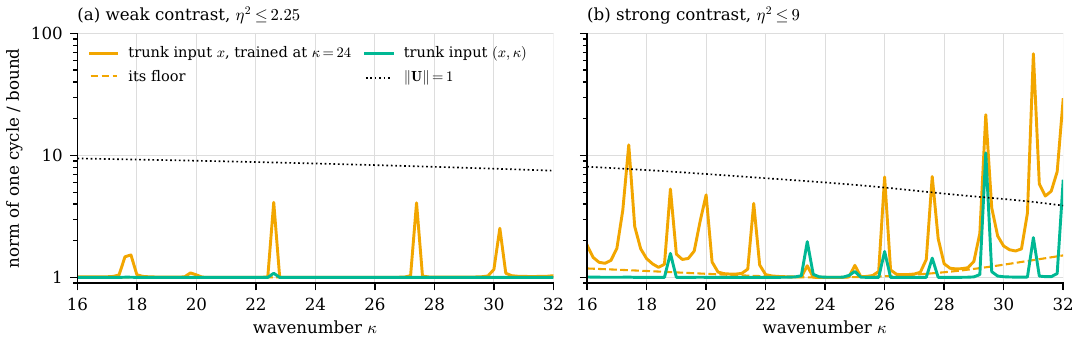}
\caption{One trunk for $\kappa\in[16,32]$, layered media, $p=32$: norm of the Galerkin cycle
divided by the lower bound at that wavenumber. Dashed: floor of the trunk trained at
$\kappa=24$. Below the dotted line one cycle contracts. One run each; the run for strong
contrast with input $(x,\kappa)$ is one of the four of Table~\ref{tab:kparam}, the others are
in addition to it.}
\label{fig:media}
\end{figure}

\begin{table}[!ht]
\centering\small
\caption{One trunk for $\kappa\in[16,32]$, $p=32$: floor of the trunk and
norm of the Galerkin cycle, divided by the bound at that wavenumber, over $81$
wavenumbers; last column: wavenumbers at which one cycle contracts in norm. Two
seeds; four for the strong contrast with input $(x,\kappa)$.}
\label{tab:kparam}
\begin{tabular}{llccccc}
\toprule
 & & \multicolumn{2}{c}{floor / bound} & \multicolumn{2}{c}{Galerkin norm / bound} & \\
Problem & Trunk input & median & max & median & max & $\norm{\mathbf{U}}<1$\\
\midrule
smooth medium         & $x$, $\kappa=24$ & 1.00 & 1.00 & 1.00 & 1.01 & 81\\
                      & $(x,\kappa)$                 & 1.00 & 1.00 & 1.00 & 1.00 & 81\\
layered, $\eta^2\le2.25$ & $x$, $\kappa=24$ & 1.00 & 1.01 & 1.01 & 4.3--4.4 & 81\\
                      & $(x,\kappa)$                 & 1.00 & 1.00 & 1.00 & 1.02--1.12 & 81\\
layered, $\eta^2\le9$    & $x$, $\kappa=24$ & 1.09 & 1.53 & 1.31 & 61--62 & 71\\
                      & $(x,\kappa)$                 & 1.00 & 1.00 & 1.00 & 3.6--10.5 & 79--81\\
Sommerfeld            & $x$, $\kappa=24$ & 1.00 & 1.00 & 1.04 & 1.21--1.27 & 81\\
                      & $(x,\kappa)$                 & 1.00 & 1.00 & 1.02--1.03 & 1.03 & 81\\
\bottomrule
\end{tabular}
\end{table}

\paragraph{Observations.}
\begin{itemize}[leftmargin=1.6em,itemsep=1pt,topsep=3pt]
  \item \emph{For mild media one wavenumber is enough.} The trunk trained at $\kappa=24$ stays at
  the bound over the whole octave, except for narrow peaks (Figure~\ref{fig:media}(a)): the span of
  the slowest modes changes little with $\kappa$.
  \item \emph{For strong contrast the trunk needs $\kappa$ as an input.} Without it the floor
  is up to $53\%$ above the bound, and one cycle no longer contracts at every wavenumber
  (Figure~\ref{fig:media}(b)). Training on the whole range without this input does not help. With
  it the floor agrees with the bound at all wavenumbers, for all four problems.
  \item \emph{The remaining peaks come from the coarse solve and not from the trunk.} They sit at
  wavenumbers where $\min_j|1-s_j|$ is of order $10^{-5}$, while the floor there is unchanged.
  With $\kappa$ as input their height is at most $1.12$ times the bound for the weak contrast. For the
  strong one it varies from run to run, between about $4$ and $10$ times the bound, whereas
  $\rho(\mathbf{U})$ stays within $30\%$ of it.
  \item \emph{Outside the training range} the trunk with input $(x,\kappa)$ remains accurate for a
  distance of about $2$ in $\kappa$ in the mild media, and degrades quickly for strong contrast.
\end{itemize}

\paragraph{Answer to Q4.} Yes. The slowest modes vary slowly with the wavenumber, so that one trunk
serves a whole octave and only a small Galerkin system has to be solved again. In strongly
heterogeneous media the wavenumber has to be an input of the trunk. The peaks near resonances are
those announced by the theory. A better trunk does not remove them; the natural remedy is a Krylov
method, which we consider next.

\subsection{The hybrid cycle as a preconditioner}\label{sec:krylov}

\paragraph{What we look for.} A stationary iteration is governed by its slowest mode, a Krylov
method is not. If the difficulty near a resonance is confined to a few modes, as the theory
suggests, GMRES should remove it in a few iterations.

\paragraph{Experiment.} We use the cycle, started from zero, as a right preconditioner for GMRES
\citep{saad1986gmres} without restart, as \citet{kopanicakova2025deeponet} do with the trunk-basis
correction. Problems and trunks are those of Section~\ref{sec:kparam}; we count iterations to a
relative residual of $10^{-8}$, averaged over three random right-hand sides. For comparison we
replace the trunk by piecewise-linear interpolation from every second or every fourth node, as in
geometric two-grid, and the cycle by the exact inverse of the shifted Laplacian, with $\kappa^{2}$
replaced by $(1+0.5\,i)\kappa^{2}$ \citep{erlangga2006}.

\begin{figure}[!ht]
\centering
\includegraphics[width=0.85\textwidth]{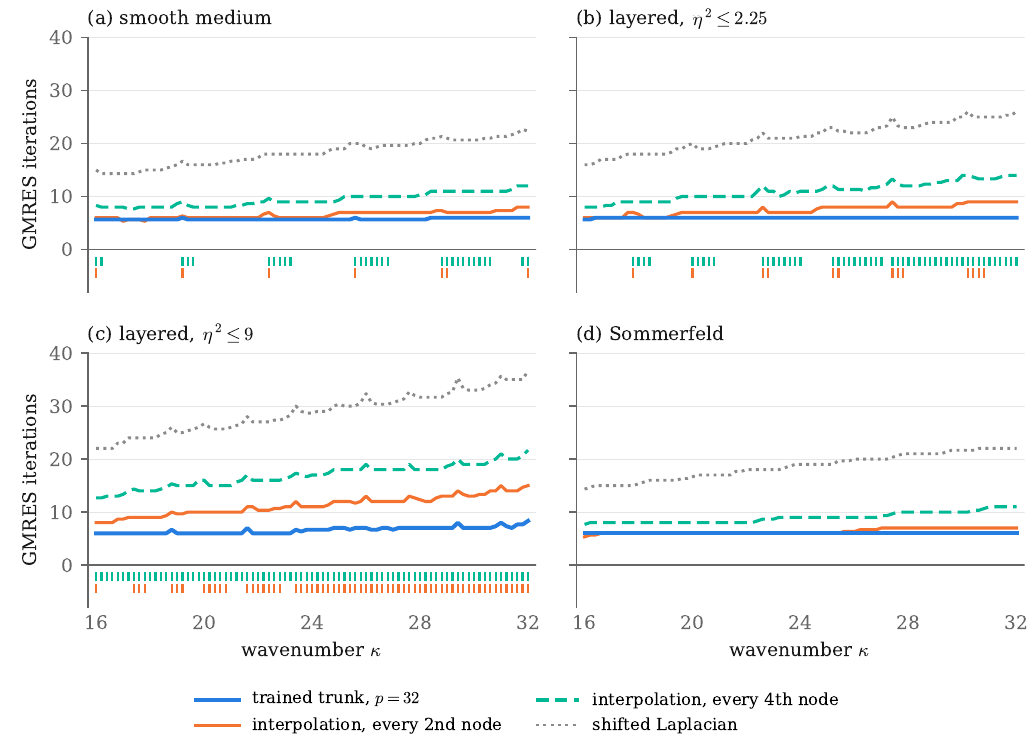}
\caption{GMRES iterations against the wavenumber (Table~\ref{tab:baseline}).
Marks below the axes: wavenumbers at which the stand-alone cycle fails, for
interpolation from every fourth node (upper row) and every second node (lower row); with
the trained trunk it never does.}
\label{fig:gmres}
\end{figure}

\begin{table}[!ht]
\centering\small
\caption{GMRES iterations, median\,/\,maximum over $81$ wavenumbers, and
number of these wavenumbers at which the cycle iterated without GMRES (`stand-alone')
reaches the tolerance within $300$ cycles. Interpolation has $p=63$ and $31$ ($64$ and
$32$ for Sommerfeld). Trained trunk: input $(x,\kappa)$, larger of two seeds.}
\label{tab:baseline}
\setlength{\tabcolsep}{4pt}
\begin{tabular}{lccccccc}
\toprule
 & shifted & \multicolumn{2}{c}{interpolation,} & \multicolumn{2}{c}{interpolation,} & \multicolumn{2}{c}{trained trunk,}\\
 & Laplacian & \multicolumn{2}{c}{every 2nd node} & \multicolumn{2}{c}{every 4th node} & \multicolumn{2}{c}{$p=32$}\\
\cmidrule(lr){2-2}\cmidrule(lr){3-4}\cmidrule(lr){5-6}\cmidrule(lr){7-8}
Problem & GMRES & GMRES & stand-alone & GMRES & stand-alone & GMRES & stand-alone\\
\midrule
smooth medium         & 18 / 23 & 6.3 / 8.0 & 74 & 9.0 / 12 & 52 & 5.7 / 6.0 & 81\\
layered, $\eta^2\le2.25$ & 21 / 26 & 7.0 / 9.0 & 68 & 11 / 14  & 30 & 6.0 / 6.0 & 81\\
layered, $\eta^2\le9$    & 29 / 37 & 11 / 15   & 18 & 17 / 22  & 0  & 6.7 / 8.3 & 81\\
Sommerfeld            & 19 / 22 & 6.0 / 7.0 & 81 & 9.0 / 11 & 81 & 6.0 / 6.0 & 81\\
\bottomrule
\end{tabular}
\end{table}

\paragraph{Observations.}
\begin{itemize}[leftmargin=1.6em,itemsep=1pt,topsep=3pt]
  \item \emph{The iteration count is almost flat.} With the trained trunk it hardly depends on the
  wavenumber or on the contrast (Figure~\ref{fig:gmres}). With interpolation of the same dimension
  it is higher and grows with both, and with the shifted Laplacian it is higher still.
  \item \emph{GMRES repairs the resonances.} For the strong contrast at $\kappa=31$ the cycle on a
  trunk without $\kappa$ as input stagnates or diverges when it is iterated alone; as a
  preconditioner it needs $9$ iterations, against $7$ for the best possible trunk.
  \item \emph{Only with the trained trunk does the stand-alone cycle converge at every wavenumber in
  all four problems} (Table~\ref{tab:baseline}). The amplified modes must be in the coarse space to an
  accuracy set by the distance to resonance, and piecewise-linear functions contain them only
  approximately.
\end{itemize}
These are iteration counts only. The trunk gives a dense coarse matrix and interpolation a
tridiagonal one, so that in one dimension the classical cycle is cheaper per iteration.

\paragraph{Answer to Q5.} Yes, and this is how we recommend to use it. The few modes that spoil the
stand-alone cycle near a resonance cost GMRES only a few iterations, as the theory suggests, and the
count stays at ten or less for every trained trunk and every wavenumber. Without a coarse correction it
is above forty.

\section{Discussion}\label{sec:concl}

A hybrid iteration whose neural corrector is linear in the residual is a
two-grid method, and its convergence can be read mode by mode in the
eigenvectors of the smoother. The stagnation reported for these methods then has
a simple explanation: a mode survives when the smoother leaves it and the
network does not remove it. Part of this cannot be repaired by training. The
span of the trunk sets a lower bound on the norm of one cycle for every branch,
linear or not, and the dimension $p$ sets one for every trunk. At fixed $p$ this
bound rises under mesh refinement, and for indefinite problems one cycle
contracts in norm only if $p$ is at least the number of negative eigenvalues,
which grows with the wavenumber. These are the counterparts of well-known facts
about coarse spaces. They are consistent with the use of HINTS inside multigrid
hierarchies and with the observation that trunk-basis coarse spaces have to be
large enough.

In practice we recommend training the trunk alone, on the trunk objective
evaluated exactly, and using the Galerkin solve as the branch. This needs no
solution data and no solves with $\mathbf{A}$: the training sees the physical problem
only through its matrix and the smoother. The dimension should exceed the number
of negative eigenvalues with a margin, since the contraction is only marginal at
equality. For a family of problems with strong contrast the parameter should be
an input of the trunk, and near a resonance the cycle should be used inside GMRES
rather than alone. For a single matrix no network is needed, because subspace
iteration gives the optimal trunk. For networks trained in any other way the gap
profile tells whether to enlarge the trunk or to improve the branch.

\paragraph{Limitations.} The bounds concern the norm of one cycle and not its
spectral radius, which can be smaller. The Galerkin cycle can lie above the
bound: by up to $19\%$ in Table~\ref{tab:master} when the smoother is not normal, unless the branch is trained as well,
by more when the objective is sampled, and near a resonance, where for strong
contrast the norm of one cycle reaches about ten times the bound even with $\kappa$ as
an input of the trunk, although $\rho(\mathbf{U})$ stays within $30\%$ of it. A bound
below the resolution of the ridge that regularises the trunk objective in training
(Appendix~\ref{sec:appimpl}) is not reached: for the one-dimensional Poisson
problem with $N=63$ the trunk stays a factor of $13$ to $15$ above it. The trunks
are trained on at most $1024$ unknowns, with wavenumbers up to $64$ in one
dimension and $12$ in two, for one network size and, except for one problem, two or three seeds.

\paragraph{Future work.} (i) Large three-dimensional problems, where a single
trunk cannot hold the growing number of amplified modes and a multilevel or
domain-decomposed trunk becomes necessary, and where the gap profile has to be
estimated from a few modes. (ii) Objectives that control the largest mode, or the
spectral radius, instead of the sum over all modes, and that contain the coarse
matrix near resonance (Remark~\ref{rem:objlimits}). (iii) Trained branches that depend on the wavenumber or the coefficient, for non-normal smoothers (Appendix~\ref{sec:appsplit}).

\appendix
\section{Complex problems and the objectives in the general setting}\label{sec:appcomplex}

This appendix extends the analysis of Section~\ref{sec:modal} to complex
matrices, which arise from damping or from absorbing boundary conditions,
and proves the properties of the training objectives of
Section~\ref{sec:objectives} in a setting that covers the positive definite,
the indefinite and the complex case at once.

\subsection{Complex problems}\label{sec:complex}

With damping or with absorbing boundary conditions the Helmholtz matrix is
complex. Throughout this subsection $\mathbf{A}\in\mathbb C^{n\times n}$ is
invertible, $\langle\cdot,\cdot\rangle$ is the Euclidean inner product on
$\mathbb C^{n}$, or any other Hermitian inner product, with norm
$\norm{\cdot}$, and $\sigma_1\ge\sigma_2\ge\dots\ge\sigma_n$ are the singular
values of $\mathbf{S}^{\nu}$ in it. Lemma~\ref{lem:modes} does not apply: the smoother
need not be self-adjoint in any inner product, its eigenvalues $s_j$ are
complex, and its eigenvectors, when they form a basis, need not be
orthogonal. The modal identity \eqref{eq:modal} still holds on whatever
eigenvectors $\mathbf{S}$ has. The lower bound survives in a form that needs no
eigenvectors at all.

\begin{theorem}[Lower bound over all trunks, general form]\label{thm:floorsv}
Let $\N:\mathbb C^{n}\to\mathbb C^{n}$ be any corrector, linear or not, with
$\N(\mathbf{r})\in\range \mathbf{T}$ for all $\mathbf{r}$, where $\mathbf{T}\in\mathbb C^{n\times p}$. Then there
is an initial error $\mathbf{e}$ with $\norm{\mathbf{e}}=1$ whose image after one cycle
satisfies
\begin{equation}\label{eq:floorsv}
  \norm{\mathbf{e}^{+}}\ \ge\ \sigma_{p+1}(\mathbf{S}^{\nu}).
\end{equation}
For a linear corrector, $\norm{\mathbf{U}}\ge\sigma_{p+1}(\mathbf{S}^{\nu})$, with equality if
$\range \mathbf{T}$ is spanned by the $p$ leading left singular vectors of $\mathbf{S}^{\nu}$
and $\mathbf{T}\mathbf{G}\mathbf{A}$ is the orthogonal projector onto it.
\end{theorem}

\begin{pf}
As for Theorem~\ref{thm:floor}. Let $\mathcal W$ be the orthogonal complement of
$\range \mathbf{T}$; if $\mathbf{S}^{\nu}\mathbf{e}\in\mathcal W$ then $\norm{\mathbf{S}^{\nu}\mathbf{e}-\mathbf{c}}\ge\norm{\mathbf{S}^{\nu}\mathbf{e}}$ for
every $\mathbf{c}\in\range \mathbf{T}$. The subspace $\{\mathbf{e}:\mathbf{S}^{\nu}\mathbf{e}\in\mathcal W\}$ has dimension at
least $n-p$, and by the Courant--Fischer characterisation of singular values
the maximum of $\norm{\mathbf{S}^{\nu}\mathbf{e}}/\norm{\mathbf{e}}$ over any subspace of dimension $n-p$
is at least $\sigma_{p+1}$. For a linear corrector the statement is also the
Eckart--Young theorem, since $\mathbf{U}=\mathbf{S}^{\nu}-\mathbf{T}\mathbf{G}\mathbf{A}\mathbf{S}^{\nu}$ differs from $\mathbf{S}^{\nu}$ by a
matrix of rank at most $p$. \qed
\end{pf}

No symmetry of $\mathbf{A}$ is used. The theorem contains
Theorem~\ref{thm:floor}, where $\mathbf{S}$ is self-adjoint in the energy inner
product, and the bound \eqref{eq:floorB}, where it is self-adjoint in that of
$\mathbf{B}^{-1}$; in both, $\sigma_j=|s|_{(j)}^{\nu}$.

\begin{corollary}[Condition on the trunk dimension]\label{cor:psigma}
If
\begin{equation}\label{eq:psigma}
  p<\#\{j:\sigma_j(\mathbf{S}^{\nu})\ge1\},
\end{equation}
there is an error that one cycle does not reduce in $\norm{\cdot}$, whatever
the corrector with range in $\range \mathbf{T}$, linear or not.
\end{corollary}

\begin{pf}
Then $\sigma_{p+1}\ge1$, and Theorem~\ref{thm:floorsv} applies. \qed
\end{pf}

This replaces the condition $p<n_-$ of Corollary~\ref{cor:pminus}. The count of Lemma~\ref{lem:inertia} is not
available, since Sylvester's law needs a real symmetric or Hermitian matrix,
and the number of singular values that are at least one can exceed the number
of eigenvalues with $|s_j|>1$.

What can be said beyond Theorem~\ref{thm:floorsv} depends on whether the
smoother is normal.

\begin{proposition}[Normal smoothers]\label{prop:normal}
Let $\mathbf{S}$ be normal in the inner product $\langle\cdot,\cdot\rangle$, with an
orthonormal basis of eigenvectors $\bm{\psi}_j$. Then $\sigma_j=|s|_{(j)}^{\nu}$,
and the results of Section~\ref{sec:indef}, that is the bound on the gap
profile, the splitting \eqref{eq:twogapsB} and the lower bounds
\eqref{eq:floorB}, hold with $\langle\cdot,\cdot\rangle$ in place
of the inner product of $\mathbf{B}^{-1}$, the orthogonal projector $\bm{\Pi}$ onto
$\range \mathbf{T}$ in place of $\bm{\Pi}_{\mathbf{B}^{-1}}$, and $|s_j|$ in place of $s_j$. This is the
case for a complex shift, $\mathbf{A}=\mathbf{H}-z\mathbf{I}$ with $\mathbf{H}$ real symmetric and
$z\in\mathbb C$, and Jacobi with a constant diagonal, in the Euclidean inner
product; the eigenvectors are then those of $\mathbf{H}$, real and orthonormal, and on
a trunk spanned by $p$ of them the Galerkin branch
$\mathbf{G}=(\mathbf{T}^{\top}\mathbf{A}\mathbf{T})^{-1}\mathbf{T}^{\top}$ satisfies $\mathbf{T}\mathbf{G}\mathbf{A}=\bm{\Pi}$. If they are the $p$
eigenvectors of largest $|s_j|$, then
$\norm{\mathbf{U}}=\rho(\mathbf{U})=|s|_{(p+1)}^{\nu}$.
\end{proposition}

\begin{pf}
For a normal matrix the singular values are the moduli of the eigenvalues,
and the proofs of the three statements use only that the $\bm{\psi}_j$ are
orthonormal eigenvectors. For the complex shift, the Jacobi matrix is a
scalar multiple of the identity, so $\mathbf{S}$ is a polynomial in $\mathbf{H}$ and has the
eigenvectors $\mathbf{v}_j$ of $\mathbf{H}$, with $\mathbf{A}\mathbf{v}_j=(\lambda_j-z)\mathbf{v}_j$ and
$\lambda_j-z\neq0$ because $\mathbf{A}$ is invertible. The rest is the proof
of Proposition~\ref{prop:invariant}, with $\mathbf{v}_j$ in place of $\bm{\psi}_j$ and $\lambda_j-z$ in
place of $1-s_j$. \qed
\end{pf}

With an absorbing boundary condition the smoother is not normal. The matrix
is then complex symmetric, $\mathbf{A}=\mathbf{A}^{\top}$, and not Hermitian, and so is $\mathbf{B}$ for
Jacobi. The orthogonality relations of Lemma~\ref{lem:modes} survive with
the transpose in place of the conjugate transpose.

\begin{lemma}[Smoother modes, complex symmetric case]\label{lem:bilinear}
Let $\mathbf{A}$ and $\mathbf{B}$ be complex symmetric and invertible,
and let $\mathbf{S}=\mathbf{I}-\mathbf{B}\mathbf{A}$ be diagonalisable. Then $\mathbf{S}$ has a basis of eigenvectors
$\bm{\psi}_1,\dots,\bm{\psi}_n$ with
\begin{equation}\label{eq:bilinear}
  \bm{\psi}_i^{\top}\mathbf{B}^{-1}\bm{\psi}_j=\delta_{ij},\qquad
  \bm{\psi}_i^{\top}\mathbf{A}\,\bm{\psi}_j=(1-s_j)\,\delta_{ij},
\end{equation}
and $s_j\neq1$ for all $j$.
\end{lemma}

\begin{pf}
$\mathbf{B}^{-1}\mathbf{S}=\mathbf{B}^{-1}-\mathbf{A}$ is complex symmetric, so
$s_j\,\bm{\psi}_i^{\top}\mathbf{B}^{-1}\bm{\psi}_j=\bm{\psi}_i^{\top}\mathbf{B}^{-1}\mathbf{S}\bm{\psi}_j
=s_i\,\bm{\psi}_i^{\top}\mathbf{B}^{-1}\bm{\psi}_j$,
and eigenvectors to different eigenvalues are orthogonal in the bilinear form of
$\mathbf{B}^{-1}$. This form is nondegenerate on $\mathbb C^{n}$, which is the direct sum
of the eigenspaces, so it is nondegenerate on each eigenspace. A nondegenerate
symmetric bilinear form over $\mathbb C$ has a basis with
$\bm{\psi}_i^{\top}\mathbf{B}^{-1}\bm{\psi}_j=\delta_{ij}$, and we take such a basis in each
eigenspace. The second relation
 follows from $\mathbf{A}\bm{\psi}_j=(1-s_j)\mathbf{B}^{-1}\bm{\psi}_j$, and $s_j=1$ would
give $\mathbf{A}\bm{\psi}_j=\mathbf{0}$. \qed
\end{pf}

Distinct eigenvalues cannot be assumed: on the square, exchanging the two
coordinates produces double eigenvalues. The relations are those of
\eqref{eq:psimodes}, but the form
$\mathbf{v}^{\top}\mathbf{B}^{-1}\mathbf{w}$ is not an inner product and the modes are not orthogonal in
any Hermitian sense. Let $\bm{\Psi}=(\bm{\psi}_1,\dots,\bm{\psi}_n)$, with condition number
$\operatorname{cond}(\bm{\Psi})$ in the norm $\norm{\cdot}$.

\begin{proposition}[Galerkin branch, complex symmetric case]\label{prop:invariantc}
Under the assumptions of Lemma~\ref{lem:bilinear}, let
$\range \mathbf{T}=\operatorname{span}\{\bm{\psi}_j:j\in J\}$ with $|J|=p$. Then the
Galerkin branch formed with the transpose, $\mathbf{G}=(\mathbf{T}^{\top}\mathbf{A}\mathbf{T})^{-1}\mathbf{T}^{\top}$,
satisfies $\mathbf{T}\mathbf{G}\mathbf{A}=\mathbf{P}_J$,
the projector onto $\range \mathbf{T}$ along the span of the remaining modes, and
\begin{equation}\label{eq:rhoc}
  \rho(\mathbf{U})=\max_{j\notin J}|s_j|^{\nu},\qquad
  \sigma_{p+1}(\mathbf{S}^{\nu})\le\norm{\mathbf{U}}\le\operatorname{cond}(\bm{\Psi})\,\max_{j\notin J}|s_j|^{\nu}.
\end{equation}
\end{proposition}

\begin{pf}
The first part is the proof of Proposition~\ref{prop:invariant} with
\eqref{eq:bilinear} in place of \eqref{eq:psimodes}, the projector
$\sum_{j\in J}\bm{\psi}_j\bm{\psi}_j^{\top}\mathbf{B}^{-1}$ being $\mathbf{P}_J$. Then
$\mathbf{U}=(\mathbf{I}-\mathbf{P}_J)\mathbf{S}^{\nu}=\bm{\Psi} \mathbf{D}\bm{\Psi}^{-1}$ with $\mathbf{D}$ diagonal, with entries $0$ for
$j\in J$ and $s_j^{\nu}$ otherwise, which gives $\rho(\mathbf{U})$ and the upper bound.
The lower bound is Theorem~\ref{thm:floorsv}. \qed
\end{pf}

\begin{remark}[Norm and spectral radius for non-normal smoothers]\label{rem:twotrunks}
For a non-normal smoother Theorem~\ref{thm:floorsv} and
Proposition~\ref{prop:invariantc} speak about different quantities and
different trunks. The bound \eqref{eq:floorsv} is on the norm, and the trunk
that attains it is spanned by singular vectors of $\mathbf{S}^{\nu}$, with a branch
that contains $\mathbf{A}^{-1}$. The Galerkin branch is exact on a trunk spanned by
eigenvectors, where it controls the spectral radius; between
$\rho(\mathbf{U})$ and $\norm{\mathbf{U}}$ stands $\operatorname{cond}(\bm{\Psi})$, so that transient growth is
possible. A trunk trained on the norm objective and used with the Galerkin
branch is therefore affected by the distance between the two trunks, which
vanishes when $\mathbf{S}$ is normal.
\end{remark}

\subsection{The objectives in the general setting}\label{sec:appobj}

This subsection proves the properties stated in
Section~\ref{sec:objectives}, for an arbitrary Hermitian inner product and
an arbitrary smoothing operator.

Throughout, $\langle\cdot,\cdot\rangle$ is a Hermitian inner product on
$\mathbb C^{n}$ with norm $\norm{\cdot}$: the energy inner product when $\mathbf{A}$
is SPD, that of $\mathbf{B}^{-1}$ in the setting of Section~\ref{sec:indef}, and the Euclidean one in that of Appendix~\ref{sec:complex}. We write $\mathbf{X}$ for the
smoothing operator of the cycle, so that
\[
  \mathbf{U}=(\mathbf{I}-\mathbf{T}\mathbf{G}\mathbf{A})\,\mathbf{X} ,
\]
with $\mathbf{X}=\mathbf{S}^{\nu}$ for the cycle of Definition~\ref{def:cycle}; $\mathbf{X}$ may equally
be a polynomial or Gauss--Seidel smoother, or smoothing combined with a
further coarse level. $\bm{\Pi}_{\mathbf{T}}$ is the orthogonal projector onto $\range \mathbf{T}$,
$\sigma_1\ge\dots\ge\sigma_n$ are the singular values of $\mathbf{X}$ and $\mathbf{u}_j$ its
left singular vectors, all in this inner product. For a linear map $\mathbf{Y}$ we
write $\mathbf{Y}^{\dagger}$ for its adjoint and
\[
  \norm{\mathbf{Y}}_F^{2}=\sum_{j}\norm{\mathbf{Y}\mathbf{q}_j}^{2}=\operatorname{tr}\bigl(\mathbf{Y}^{\dagger}\mathbf{Y}\bigr)
\]
for any orthonormal basis $\mathbf{q}_1,\dots,\mathbf{q}_n$. In matrix terms, if
$\langle \mathbf{v},\mathbf{w}\rangle=\mathbf{w}^{*}\mathbf{M}\mathbf{v}$ then $\mathbf{X}^{\dagger}=\mathbf{M}^{-1}\mathbf{X}^{*}\mathbf{M}$ and, for the
trunk as a map from $\mathbb C^{p}$ with the Euclidean inner product,
$\mathbf{T}^{\dagger}=\mathbf{T}^{*}\mathbf{M}$; here $\mathbf{M}=\mathbf{A}$, $\mathbf{B}^{-1}$ or $\mathbf{I}$. 

\begin{proposition}[Splitting of the Frobenius norm]\label{prop:frob}
For every trunk $\mathbf{T}$ of full rank and every branch $\mathbf{G}$,
\begin{equation}\label{eq:frobsplit}
  \norm{\mathbf{U}}_F^{2}=\norm{(\mathbf{I}-\bm{\Pi}_{\mathbf{T}})\mathbf{X}}_F^{2}+\norm{(\bm{\Pi}_{\mathbf{T}}-\mathbf{T}\mathbf{G}\mathbf{A})\mathbf{X}}_F^{2}.
\end{equation}
If $\mathbf{X}=\mathbf{S}^{\nu}$ and $\mathbf{S}$ has an orthonormal basis of eigenvectors, the two
terms are $\sum_j|s_j|^{2\nu}\sin^{2}\theta_j$ and
$\sum_j|s_j|^{2\nu}\delta_j^{2}$, the sums of the squared representation gaps
and of the squared branch gaps.
\end{proposition}

\begin{pf}
$\mathbf{U}=(\mathbf{I}-\bm{\Pi}_{\mathbf{T}})\mathbf{X}+(\bm{\Pi}_{\mathbf{T}}-\mathbf{T}\mathbf{G}\mathbf{A})\mathbf{X}$. For every vector $\mathbf{q}$ the first term maps $\mathbf{q}$
into the orthogonal complement of $\range \mathbf{T}$ and the second into
$\range \mathbf{T}$, so $\norm{\mathbf{U}\mathbf{q}}^{2}$ is the sum of the two squared norms; sum over
an orthonormal basis. If the basis consists of eigenvectors $\bm{\psi}_j$ of $\mathbf{S}$,
then $(\mathbf{I}-\bm{\Pi}_{\mathbf{T}})\mathbf{X}\bm{\psi}_j=s_j^{\nu}(\mathbf{I}-\bm{\Pi}_{\mathbf{T}})\bm{\psi}_j$ and
$(\bm{\Pi}_{\mathbf{T}}-\mathbf{T}\mathbf{G}\mathbf{A})\mathbf{X}\bm{\psi}_j=s_j^{\nu}\mathbf{d}_j$, with $\mathbf{d}_j$ as in \eqref{eq:split} and \eqref{eq:twogapsB}. \qed
\end{pf}

In this setting the trunk objective of Definition~\ref{def:objectives} is
\begin{equation}\label{eq:gobjhgen}
  L(\mathbf{T})=\frac{\norm{(\mathbf{I}-\bm{\Pi}_{\mathbf{T}})\mathbf{X}}_F^{2}}{\norm{\mathbf{X}}_F^{2}}
      =\frac{\sum_j\sigma_j^{2}\sin^{2}\theta_j}{\sum_j\sigma_j^{2}},
\end{equation}
with $\theta_j$ the angle between the left singular vector $\mathbf{u}_j$ and
$\range \mathbf{T}$, and the branch objective for a given trunk is
\begin{equation}\label{eq:bobjgen}
  J_{\mathbf{T}}(\mathbf{G})=\frac{\norm{(\bm{\Pi}_{\mathbf{T}}-\mathbf{T}\mathbf{G}\mathbf{A})\mathbf{X}}_F^{2}}{\norm{\mathbf{X}}_F^{2}},
\end{equation}
so that $\norm{\mathbf{U}}_F^{2}/\norm{\mathbf{X}}_F^{2}=L(\mathbf{T})+J_{\mathbf{T}}(\mathbf{G})$ by \eqref{eq:frobsplit}.

For a normal smoother $\sigma_j=|s|_{(j)}^{\nu}$ and the $\mathbf{u}_j$ are the
smoother modes, so that these are the objectives of Section~\ref{sec:objectives}.

\begin{proposition}[The trunk objective]\label{prop:trunkobj}
\begin{enumerate}[leftmargin=2.2em,label=(\roman*)]
  \item
$L$ depends on $\mathbf{T}$ only through $\range \mathbf{T}$, and
  \begin{equation}\label{eq:gobjtracegen}
    L(\mathbf{T})=1-\frac{\operatorname{tr}\bigl((\mathbf{T}^{\dagger}\mathbf{T})^{-1}\,\mathbf{T}^{\dagger}\mathbf{X}\mathbf{X}^{\dagger}\mathbf{T}\bigr)}
                {\operatorname{tr}\bigl(\mathbf{X}^{\dagger}\mathbf{X}\bigr)} .
  \end{equation}
  \item The minimum of $L$ over all $\mathbf{T}$ with $p$ columns is
  $\sum_{j>p}\sigma_j^{2}\big/\sum_j\sigma_j^{2}$. It is attained by every
  trunk whose range is spanned by $\mathbf{u}_1,\dots,\mathbf{u}_p$, and by no other if
  $\sigma_p>\sigma_{p+1}$.
  \item For such a trunk $\norm{(\mathbf{I}-\bm{\Pi}_{\mathbf{T}})\mathbf{X}}=\sigma_{p+1}$: a minimiser of $L$
  also attains the lower bound of Theorem~\ref{thm:floorsv} on the norm of
  one cycle.
  \item Without smoothing there is no objective for the trunk: for $\mathbf{X}=\mathbf{I}$,
  $L(\mathbf{T})=1-p/n$ for every $\mathbf{T}$.
\end{enumerate}
\end{proposition}

\begin{pf}
(i) $\bm{\Pi}_{\mathbf{T}}$ depends only on $\range \mathbf{T}$. Since $\bm{\Pi}_{\mathbf{T}}\mathbf{X}$ and $(\mathbf{I}-\bm{\Pi}_{\mathbf{T}})\mathbf{X}$ have
orthogonal ranges,
\[
  \norm{(\mathbf{I}-\bm{\Pi}_{\mathbf{T}})\mathbf{X}}_F^{2}=\norm{\mathbf{X}}_F^{2}-\norm{\bm{\Pi}_{\mathbf{T}}\mathbf{X}}_F^{2},\qquad
  \norm{\bm{\Pi}_{\mathbf{T}}\mathbf{X}}_F^{2}=\operatorname{tr}(\mathbf{X}^{\dagger}\bm{\Pi}_{\mathbf{T}}\mathbf{X})
  =\operatorname{tr}(\bm{\Pi}_{\mathbf{T}}\mathbf{X}\mathbf{X}^{\dagger}),
\]
with $\bm{\Pi}_{\mathbf{T}}=\mathbf{T}(\mathbf{T}^{\dagger}\mathbf{T})^{-1}\mathbf{T}^{\dagger}$.
(ii) $\bm{\Pi}_{\mathbf{T}}\mathbf{X}$ has rank at most $p$, so by the Eckart--Young theorem
$\norm{\mathbf{X}-\bm{\Pi}_{\mathbf{T}}\mathbf{X}}_F^{2}\ge\sum_{j>p}\sigma_j^{2}$, with equality, when
$\sigma_p>\sigma_{p+1}$, only if $\bm{\Pi}_{\mathbf{T}}\mathbf{X}$ is the truncated singular value
decomposition of $\mathbf{X}$, whose range is the span of $\mathbf{u}_1,\dots,\mathbf{u}_p$; that span
is then contained in $\range \mathbf{T}$ and has the same dimension. Conversely, for
such a trunk $\bm{\Pi}_{\mathbf{T}}\mathbf{X}$ is the truncated decomposition.
(iii) Then $(\mathbf{I}-\bm{\Pi}_{\mathbf{T}})\mathbf{X}$ consists of the remaining terms of the decomposition.
(iv) $\norm{\mathbf{I}-\bm{\Pi}_{\mathbf{T}}}_F^{2}=n-p$. \qed
\end{pf}

For SPD $\mathbf{A}$, in the energy inner product and with $\mathbf{X}=\mathbf{S}^{\nu}$, one has
$\mathbf{T}^{\dagger}\mathbf{T}=\mathbf{T}^{\top}\mathbf{A}\mathbf{T}$ and $\mathbf{T}^{\dagger}\mathbf{X}\mathbf{X}^{\dagger}\mathbf{T}=\mathbf{T}^{\top}\mathbf{A}\mathbf{S}^{2\nu}\mathbf{T}$ in
\eqref{eq:gobjtracegen}, which is then \eqref{eq:gobjtrace}; in the Euclidean inner product these are $\mathbf{T}^{*}\mathbf{T}$ and
$\mathbf{T}^{*}\mathbf{X}\mathbf{X}^{*}\mathbf{T}$.

\begin{proposition}[The branch objective]\label{prop:branchobj}
Let $\mathbf{T}$ be fixed and of full rank.
\begin{enumerate}[leftmargin=2.2em,label=(\roman*)]
  \item $J_{\mathbf{T}}$ is a convex quadratic function of $\mathbf{G}$, and a branch minimises
  $J_{\mathbf{T}}$ if and only if it minimises $\norm{\mathbf{U}}_F^{2}$ over all branches on
  this trunk.
  \item $J_{\mathbf{T}}(\mathbf{G})=0$ if and only if $\mathbf{T}\mathbf{G}\mathbf{A}\mathbf{X}=\bm{\Pi}_{\mathbf{T}}\mathbf{X}$. If $\mathbf{X}$ is invertible this
  means $\mathbf{T}\mathbf{G}\mathbf{A}=\bm{\Pi}_{\mathbf{T}}$, that is,
  \begin{equation}\label{eq:idealG}
    \mathbf{G}=(\mathbf{T}^{\dagger}\mathbf{T})^{-1}\mathbf{T}^{\dagger}\mathbf{A}^{-1}.
  \end{equation}
  For SPD $\mathbf{A}$ in the energy inner product this is the Galerkin branch
  $(\mathbf{T}^{\top}\mathbf{A}\mathbf{T})^{-1}\mathbf{T}^{\top}$, which contains no inverse of $\mathbf{A}$; in the inner
  product of $\mathbf{B}^{-1}$ it is the branch \eqref{eq:idealbranch}.
  \item $J_{\mathbf{T}}$ can be minimised without $\mathbf{A}^{-1}$ and without a coarse inverse,
  because
  \[
    \norm{\mathbf{U}}_F^{2}=\norm{\mathbf{X}}_F^{2}
      -2\operatorname{Re}\operatorname{tr}\bigl(\mathbf{X}^{\dagger}\,\mathbf{T}\mathbf{G}\mathbf{A}\,\mathbf{X}\bigr)
      +\norm{\mathbf{T}\mathbf{G}\mathbf{A}\mathbf{X}}_F^{2}
  \]
  involves only products with $\mathbf{T}$, $\mathbf{G}$, $\mathbf{A}$ and $\mathbf{X}$. For SPD $\mathbf{A}$, the energy
  inner product and $\mathbf{X}=\mathbf{S}^{\nu}$,
  \begin{equation}\label{eq:bobjA}
    L(\mathbf{T})+J_{\mathbf{T}}(\mathbf{G})=\Bigl[\operatorname{tr}\mathbf{S}^{2\nu}-2\operatorname{tr}(\mathbf{G}\mathbf{Q}\mathbf{T})
        +\operatorname{tr}\bigl(\mathbf{G}\mathbf{Q}\mathbf{G}^{\top}\mathbf{T}^{\top}\mathbf{A}\mathbf{T}\bigr)\Bigr]
        \Big/\operatorname{tr}\mathbf{S}^{2\nu},\qquad \mathbf{Q}=\mathbf{A}\mathbf{S}^{2\nu}.
  \end{equation}
\end{enumerate}
\end{proposition}

\begin{pf}
(i) $\mathbf{G}\mapsto(\bm{\Pi}_{\mathbf{T}}-\mathbf{T}\mathbf{G}\mathbf{A})\mathbf{X}$ is affine, and the squared norm of an affine map
is a convex quadratic; by \eqref{eq:frobsplit} the two objectives differ by
$\norm{(\mathbf{I}-\bm{\Pi}_{\mathbf{T}})\mathbf{X}}_F^{2}$, which does not depend on $\mathbf{G}$. (ii) The first
statement is that a norm vanishes. If $\mathbf{X}$ is invertible then $\mathbf{T}\mathbf{G}\mathbf{A}=\bm{\Pi}_{\mathbf{T}}
=\mathbf{T}(\mathbf{T}^{\dagger}\mathbf{T})^{-1}\mathbf{T}^{\dagger}$, and since $\mathbf{T}$ has full rank,
$\mathbf{G}\mathbf{A}=(\mathbf{T}^{\dagger}\mathbf{T})^{-1}\mathbf{T}^{\dagger}$. In the energy inner product
$\mathbf{T}^{\dagger}=\mathbf{T}^{\top}\mathbf{A}$. (iii) Expand
$\operatorname{tr}\bigl(\mathbf{X}^{\dagger}(\mathbf{I}-\mathbf{T}\mathbf{G}\mathbf{A})^{\dagger}(\mathbf{I}-\mathbf{T}\mathbf{G}\mathbf{A})\mathbf{X}\bigr)$; in the
energy inner product $(\mathbf{T}\mathbf{G}\mathbf{A})^{\dagger}=\mathbf{G}^{\top}\mathbf{T}^{\top}\mathbf{A}$ and
$\mathbf{S}^{\dagger}=\mathbf{S}$. \qed
\end{pf}

\begin{corollary}[Training trunk and branch separately]\label{cor:separate}
Over all trunks with $p$ columns and all branches,
\[
  \min_{\mathbf{T},\mathbf{G}}\norm{\mathbf{U}}_F^{2}=\sum_{j>p}\sigma_j^{2},
\]
and a pair $(\mathbf{T},\mathbf{G})$ attains the minimum if and only if $\mathbf{T}$ minimises $L$ and
$\mathbf{G}$ minimises $J_{\mathbf{T}}$ with $J_{\mathbf{T}}(\mathbf{G})=0$. Minimising $L$ over the trunk first,
and $J_{\mathbf{T}}$ over the branch afterwards, therefore gives a global minimiser of
the joint problem, and for it $\norm{\mathbf{U}}=\sigma_{p+1}$, the lower bound of
Theorem~\ref{thm:floorsv}.
\end{corollary}

\begin{pf}
By \eqref{eq:frobsplit} and Proposition~\ref{prop:trunkobj}(ii),
$\norm{\mathbf{U}}_F^{2}\ge\norm{(\mathbf{I}-\bm{\Pi}_{\mathbf{T}})\mathbf{X}}_F^{2}\ge\sum_{j>p}\sigma_j^{2}$, with
equality in the first step if and only if $J_{\mathbf{T}}(\mathbf{G})=0$ and in the second if
and only if $\mathbf{T}$ minimises $L$. The branch \eqref{eq:idealG} shows that
$J_{\mathbf{T}}(\mathbf{G})=0$ can be reached, also for singular $\mathbf{X}$ since then $\mathbf{T}\mathbf{G}\mathbf{A}=\bm{\Pi}_{\mathbf{T}}$
still holds. Then $\mathbf{U}=(\mathbf{I}-\bm{\Pi}_{\mathbf{T}})\mathbf{X}$, and
Proposition~\ref{prop:trunkobj}(iii) gives the norm. \qed
\end{pf}

\section{Further neural correctors in two-grid form}\label{sec:appinstances}

This appendix gives the details behind the last three rows of Table~\ref{tab:instances}, with
the trunk matrix $\mathbf{T}$ of \eqref{eq:T} and the sensor map $\mathbf{E}$.

\paragraph{MIONet.} The network of \citet{hu2025mionet} multiplies the outputs of a nonlinear
branch for the coefficient $k$ and of a linear branch for the residual, as a MIONet
\citep{jin2022mionet} does with several inputs,
\begin{equation}\label{eq:mionet}
  \N(k,\mathbf{r})(\mathbf{x})=\sum_{j=1}^{p}c_j(k)\,(\mathbf{W}\mathbf{E}\mathbf{r})_j\,\tau_j(\mathbf{x}),
  \qquad \mathbf{c}(k)\in\R^{p}.
\end{equation}
For each fixed $k$ this has the form \eqref{eq:TG} with
$\mathbf{G}=\diag(\mathbf{c}(k))\mathbf{W}\mathbf{E}$. The biases in the residual branch and at the
output have to be removed, as is done there; otherwise $\N(0)\neq0$, and the iteration has fixed
points with nonzero residual.

\paragraph{HINTS.} The DeepONet of \citet{zhang2024hints} has a ReLU branch that takes $k$ and
$\mathbf{r}$ together, with the residual normalised before inference and rescaled after,
\begin{equation}\label{eq:Tg}
  \N(\mathbf{r})=\norm{\mathbf{r}}\,\mathbf{T}\,\beta\bigl(k,\mathbf{E}\mathbf{r}/\norm{\mathbf{r}}\bigr) .
\end{equation}
There is no matrix $\mathbf{G}$, but every correction lies in $\range \mathbf{T}$.

\paragraph{Fourier neural solver.} The corrector of \citet{cui2025fns} is
$\Mb=\mathbf{F}\,\mathbf{C}\,\widetilde{\bm{\Lambda}}\,\mathbf{C}^{*}\mathbf{F}^{-1}$, with $\mathbf{F}$ the
unitary discrete Fourier matrix, $\mathbf{C}$ a convolution on the Fourier coefficients and
$\widetilde{\bm{\Lambda}}$ diagonal, the last two produced from the PDE parameters by two
subnetworks. With $J=\{j:\widetilde\Lambda_{jj}\neq0\}$ and $p=|J|$ it has the form
\eqref{eq:TG},
\begin{equation}\label{eq:fnsTG}
  \mathbf{T}=(\mathbf{F}\mathbf{C})_{J}\in\mathbb C^{n\times p},\qquad
  \mathbf{G}=\widetilde{\bm{\Lambda}}_{J}\,\mathbf{T}^{*}.
\end{equation}
The restriction is tied to the prolongation, and the coarse solve is diagonal; it is the
Galerkin branch if and only if $\mathbf{T}^{*}\mathbf{A}\mathbf{T}=\widetilde{\bm{\Lambda}}_J^{-1}$, for
instance when the columns of $\mathbf{T}$ are eigenvectors of $\mathbf{A}$. The coarse dimension is
not fixed: a trained $\widetilde{\bm{\Lambda}}$ has no zero entries in general, so that $p=n$. There
is then no representation gap, and the method is limited by its diagonal coarse solve alone. This
is the opposite extreme to a DeepONet, whose trunk dimension is small and fixed.

\section{Further experiments}\label{sec:app}

\subsection{Training the branch on its objective}\label{sec:appsplit}

When the smoother is not normal, the minimiser of the branch objective is not the
Galerkin branch but the ideal branch \eqref{eq:idealG}. We test whether it can be
reached by training, and give a lower bound for branches that do not see the whole
residual.

\paragraph{Absorbing boundaries in two dimensions, $p=32$.} On the eight trunks of Table~\ref{tab:master} the Galerkin branch gives a norm of $0.752$ to $0.773$. A dense complex branch trained on $J_{\mathbf{T}}$, evaluated exactly, with Adam and step $10^{-3}$, reaches the floor of its trunk, $0.6477$ to $0.6486$, to four digits: within $500$ steps from the Galerkin branch, on all eight trunks, and within $4000$ steps from zero, on the four trunks tried. The spectral radius is then $0.595$ to $0.598$. The branch problem is thus as easy as its convexity suggests, and training trunk and branch one after the other brings the norm to within about $0.2\%$ of the bound.
For the Sommerfeld problem in one dimension at $\kappa=24$ (trunks of
Section~\ref{sec:kparam}) a dense branch trained from zero on $J_{\mathbf{T}}$ gives a norm of
$0.1175$, which is the bound, where the Galerkin branch gives $0.1199$ to $0.1200$.

\paragraph{A branch that samples the residual.} In HINTS the branch sees the residual only
through its values at $m$ sensors, $\mathbf{G}=\mathbf{K}\mathbf{R}$ with $\mathbf{R}\in\R^{m\times n}$ a
sampling matrix. An error with $\mathbf{R}\mathbf{A}\mathbf{S}^{\nu}\mathbf{e}=\mathbf{0}$ then receives no
correction, whatever the trunk and the branch, so that
\[
  \norm{\mathbf{U}}_{\mathbf{A}}\ \ge\ \max\bigl\{\norm{\mathbf{S}^{\nu}\mathbf{e}}_{\mathbf{A}}/\norm{\mathbf{e}}_{\mathbf{A}}:\ \mathbf{R}\mathbf{A}\mathbf{S}^{\nu}\mathbf{e}=\mathbf{0}\bigr\} .
\]
This second bound is due to aliasing: a smooth and an oscillatory mode with the same values at
the sensors can cancel each other there. For diffusion with $p=32$, $\nu=10$ and $32$ equispaced
sensors it is $0.112$, $0.995$ and $0.9998$ for $N=127$, $255$ and $511$, against $0.098$, $0.574$
and $0.872$ for the bound of Theorem~\ref{thm:floor}. With a fixed number of sensors the cycle
therefore stagnates under mesh refinement. The Galerkin branch, which takes the residual through
$\mathbf{T}^{\top}$, does not have this limit. \citet{melchers2026coarse} report the same behaviour
inside a Krylov method.

\subsection{Diffusion problems and mesh refinement}\label{sec:apppoisson}

This section completes Section~\ref{sec:galerkin} for diffusion problems. The trunks are trained
in the same way, for $k=1$ in one and two dimensions, and evaluated on finer meshes without
retraining. In the variable-coefficient problem
$k=\exp\bigl(\sum_{l=1}^{3}a_l\sin(l\pi x)\bigr)$, $a\sim U(-1,1)^3$; the trunk also receives
$\log k$ at $16$ sensors, is trained with four new coefficients per step, and is evaluated at $20$
coefficients not used in training.

\begin{table}[!ht]
\centering\small
\caption{As Table~\ref{tab:master}, for diffusion problems, in the energy
norm. Rows marked $\to$: the trunk of the row above on a finer mesh, without
retraining. Variable coefficient: medians over $20$ test coefficients.}
\label{tab:poisson}
\setlength{\tabcolsep}{4.5pt}
\begin{tabular}{llcccc}
\toprule
Problem & size & $p$ & bound & floor of the trunk & Galerkin cycle\\
\midrule
Poisson 1D                     & $N=63$   & 32 & $1.65\cdot10^{-5}$ & $2.1\cdot10^{-4}$--$2.4\cdot10^{-4}$ & $5.8\cdot10^{-4}$--$1.6\cdot10^{-3}$\\
\quad$\to$                     & $N=127$  & 32 & 0.098 & 0.118--0.124 & 0.120--0.125\\
\quad$\to$                     & $N=255$  & 32 & 0.574 & 0.596--0.604 & 0.598--0.605\\
\quad$\to$                     & $N=511$  & 32 & 0.872 & 0.880--0.882 & 0.880--0.883\\
Poisson 2D                     & $31\times31$ & 32 & 0.3707 & 0.3707 & 0.3707\\
\quad$\to$                     & $63\times63$ & 32 & 0.7845 & 0.7845 & 0.7845\\
variable coefficient 1D        & $N=63$   & 16 & 0.0843 & 0.0843--0.0844 & 0.0844--0.0845\\
\bottomrule
\end{tabular}
\end{table}

\paragraph{Attainment of the bound.} In two dimensions, and for the variable coefficient, the
trained trunk is at the bound (Table~\ref{tab:poisson}). For the variable coefficient the cycle is
within $0.5\%$ of it at each of the $20$ test coefficients, whereas a trunk that does not see the
coefficient is $38$ to $45\%$ above it in the worst case. The exception is the one-dimensional
problem with $N=63$. Its bound, $1.65\cdot10^{-5}$, corresponds to a minimum of $L$ of
$1.6\cdot10^{-10}$, far below the ridge of $10^{-8}$ used in training
(Appendix~\ref{sec:appimpl}). The last modes of the trunk then carry no weight, and the floor stays
near $2\cdot10^{-4}$. The cycle is still an excellent one, since the smoother alone leaves up to one.

\paragraph{Transfer to finer meshes.} The trunk consists of functions and can be evaluated on any
mesh. In two dimensions it stays at the bound after refinement. In one dimension it is $22$ to
$27\%$ above it for $N=127$ and $1\%$ for $N=511$. The bound itself rises, as explained in
Section~\ref{sec:floor}: the first mode outside the trunk is a fixed function, which looks smoother
to the smoother on each finer mesh. In a classical two-grid method the coarse space grows with the
mesh, and the bound stays constant.

\subsection{Evaluation of the trunk objective and implementation}\label{sec:appimpl}

\paragraph{Exact evaluation.} Let $\mathbf{X}=\mathbf{S}^{\nu}$, and let $\dagger$ denote the
adjoint in the inner product of $\mathbf{M}$, so that
$\mathbf{T}^{\dagger}=\mathbf{T}^{\top}\mathbf{M}$ for real problems. A training step on
\eqref{eq:gobjtrace}, or on its general form \eqref{eq:gobjtracegen} for complex problems,
needs $\mathbf{X}^{\dagger}\mathbf{T}$ and, for the gradient,
$\mathbf{X}(\mathbf{X}^{\dagger}\mathbf{T})$. These are $2p\nu$ products with $\mathbf{A}$ and its
adjoint; no matrix is formed, and objective and gradient are exact. For a family of
problems that depends on a parameter $\mu$, a wavenumber or a coefficient, one trunk,
possibly with $\mu$ as an input, is trained on the average of $L(\mathbf{T}(\mu);\mu)$, with a
few values of $\mu$ drawn at every step.

\paragraph{Sampled evaluation.} Alternatively,
$L(\mathbf{T})=\mathbb E\norm{(\mathbf{I}-\bm{\Pi}_{\mathbf{T}})\mathbf{X}\bm{\xi}}^{2}\big/\mathbb E\norm{\mathbf{X}\bm{\xi}}^{2}$
can be sampled on $m$ smoothed random vectors at $m\nu$ products; these are probes for a
trace, as in \citet{hutchinson1990}, not data. Sampling is cheaper only for $p>m/2$ and
costs accuracy (Section~\ref{sec:galerkin}).

\paragraph{Ridge.} A trunk network at initialisation is numerically rank-deficient: in one
dimension only eight of its $16$ or $32$ singular values lie above $10^{-8}$ times the
largest. In training we therefore replace $(\mathbf{T}^{\dagger}\mathbf{T})^{-1}$ by
$(\mathbf{T}^{\dagger}\mathbf{T}+\varepsilon\lambda \mathbf{I})^{-1}$, with $\lambda$ the largest
eigenvalue of $\mathbf{T}^{\dagger}\mathbf{T}$ and $\varepsilon=10^{-8}$. This ridge drives the
trunk towards full numerical rank. Its bias matters only when the minimum of $L$ is not
well above $\varepsilon$, as for the Poisson problem with $N=63$
(Appendix~\ref{sec:apppoisson}). All reported quantities are computed without it.
Orthogonalising the trunk inside the loss did worse for that problem, and a ridge of
$10^{-12}$ failed.

\paragraph{Implementation.} For complex problems the trunk has $2p$ real outputs. A linear
branch $\mathbf{W}$ is initialised to zero. The networks, their gradients and the Adam
optimiser are implemented directly in NumPy and SciPy, in double precision and on CPU; no
deep-learning framework is used. The runs were made on a laptop (Apple MacBook Pro with an
M5 processor) and on a two-core cloud machine, and a single training takes between one and
thirty-five minutes. The two-dimensional problems have about $17$ (Dirichlet) and $16$
(absorbing) points per wavelength.

\section*{CRediT authorship contribution statement}
\textbf{Jan Willem van Beek:} Conceptualization, Methodology, Software,
Investigation, Writing -- original draft. \textbf{Victorita Dolean:}
Conceptualization, Methodology, Supervision, Writing -- review \& editing.
\textbf{Florian Richard:} Formal analysis, Software, Investigation.

\section*{Declaration of competing interest}
The authors declare that they have no known competing financial interests or
personal relationships that could have appeared to influence the work
reported in this paper.

\section*{Data and code availability}
The code that reproduces all tables and figures is available at
\url{https://github.com/jwfvanbeek/dlhim_theory}.

\section*{Declaration of generative AI and AI-assisted technologies in the manuscript preparation process}
During the preparation of this work, the authors used Claude (Anthropic) as an assistant throughout the project: to search and
summarise the literature, to propose, derive and check mathematical
statements and proofs, to write the code of the numerical experiments and to
run part of them, and to draft and revise large parts of the text. The
research questions, the selection of the results and experiments, and all
decisions on the content were made by the authors, who checked the
mathematical arguments and the reported numbers against the logs of the runs
and reviewed and edited the text. The authors take full responsibility for
the content of the published article.

\section*{Acknowledgements}
The start of this work would not have been possible without the internship of the third author, F.~Richard, funded by École Polytechnique, Paris.

\bibliographystyle{cas-model2-names}
\bibliography{main}

\end{document}